\documentclass{article}
\usepackage{PRIMEarxiv}
\usepackage[utf8]{inputenc}
\usepackage[T1]{fontenc}
\usepackage{amsmath,amsfonts,amssymb,amsthm}
\usepackage{graphicx,booktabs,multirow,nicefrac,float,microtype}
\usepackage[hidelinks]{hyperref}

\numberwithin{equation}{section}
\theoremstyle{remark}
\newtheorem{remark}{Remark}[section]
\title{A Pressure-Driven Random Feature Method for Porous Medium Equations with Free Boundaries}
\author{
  Siyuan Lang \qquad Zhiyue Zhang\thanks{Corresponding author.} \\
  \normalfont School of Mathematical Sciences, Ministry of Education Key Laboratory for NSLSCS \\
  \normalfont Nanjing Normal University \\
  \normalfont\texttt{2679040392@qq.com} \qquad \texttt{zhangzhiyue@njnu.edu.cn}
}

\begin{document}
\maketitle
\begin{abstract}
In the porous medium equation (PME), the diffusion coefficient vanishes at
zero density, allowing compactly supported solutions with an unknown moving
interface separating positive density from vacuum. The density can lose
smoothness across this interface, and its gradient may become unbounded as
the interface is approached from the positive-density side. Both effects pose
challenges for neural-network approximation. In this work, we introduce the support boundary as an augmented free boundary
in space-time that defines the evolving support and
develop a coupled framework that uses the random feature method (RFM)
to approximate the pressure and the augmented free boundary separately. This formulation exploits the improved regularity of the
pressure variable on the interior side of the free boundary and relates the
normal velocity of the free boundary to the one-sided pressure gradient through Darcy's law.
Furthermore, we incorporate a mass-normalization layer into the pressure
representation, enforcing mass conservation as a hard constraint regardless of the
errors in the computed pressure and free-boundary position. For changes in support topology, we use an event-driven formulation
that treats the event time as an additional unknown and imposes the
corresponding event condition at that time. We use Gauss--Newton iterations to solve the resulting nonlinear
least-squares problem jointly for the output coefficients of the pressure
and free-boundary representations and, when present, the event time. Barenblatt benchmarks for the PME in one to three
dimensions demonstrate accurate approximations of the pressure variable,
density, and augmented free boundary, with discrete mass errors near machine
precision. The event formulation is tested on hole filling and support
merging; additional experiments cover waiting-time behavior, nonconvex support
evolution, and capillary-driven and anisotropic diffusion.
\end{abstract}


\section{Introduction}
\label{sec:intro}

Nonlinear degenerate parabolic equations arise in gas flow through porous
media \cite{leibenzon1930motion,barenblatt1952some}, groundwater flow
\cite{boussinesq1904recherches}, viscous gravity currents
\cite{gratton1998evolution}, nonlinear heat conduction
\cite{vazquez2006porous}, and density-dependent diffusion in biological
models \cite{murray2007mathematical}. A basic prototype is the PME
\begin{equation}
\label{eq:standard_pme}
    \partial_t u=\Delta(u^m),\qquad m>1.
\end{equation}
The diffusion coefficient \(m u^{m-1}\) vanishes at zero density.
This degeneracy leads to finite-speed propagation of the support.
In particular, solutions with nonnegative, compactly supported initial
data remain compactly supported at every finite time
\cite{aronson1969regularity,aronson1970regularity,
vazquez1992introduction,vazquez2006porous}. Here, we define the positivity set $\Omega(t)$ and
the support boundary $\Gamma(t)$ by
\begin{equation}
\label{eq:positivity_set_definition}
    \Omega(t)=\{\boldsymbol{x}:u(\boldsymbol{x},t)>0\},
    \qquad
    \Gamma(t)=\partial\Omega(t).
\end{equation}
The support boundary $\Gamma(t)$ separates the positivity set from the vacuum region,
and its location and evolution are determined by the solution.
At regular points of $\Gamma(t)$, Darcy's law relates the normal velocity
to the one-sided pressure gradient \cite{ngo2019adaptive}.
The main numerical difficulties arise from the loss of smoothness across
\(\Gamma(t)\), the reduced regularity of the density \(u\) near \(\Gamma(t)\)
within \(\Omega(t)\), and the unknown evolution of the positivity set.
For initial data sufficiently flat near a boundary point, the numerical
method must also capture the local waiting time before the boundary
begins to move \cite{lacey1982waiting,aronson1983initially}.

Classical numerical methods for the PME and related degenerate parabolic
equations differ in their treatment of the evolving support.
One approach approximates the density on a fixed mesh, as in the finite
volume and finite element schemes analyzed in~\cite{droniou2020gradient},
and can recover the support from the computed field.
Fixed-grid schemes can preserve nonnegativity~\cite{gu2020bound,cheng2022new,vijaywargiya2024two,yan2024entropy},
conserve mass through local flux balances~\cite{eymard2000finite},
or satisfy a semidiscrete entropy inequality~\cite{bessemoulin2012finite,sun2018discontinuous}.
High-order approximations include weighted essentially non-oscillatory
(WENO) schemes~\cite{liu2011high,arbogast2019finite,jiang2021high,xu2025high}
and discontinuous Galerkin methods~\cite{zhang2009numerical,tao2023oscillation}.
In one dimension, finite-difference schemes advance the left and right
interfaces using one-sided approximations to the pressure gradient
\cite{dibenedetto1984interface,monsaingeon2016explicit}.
Moving-mesh finite element methods adapt the mesh as the support
evolves \cite{ngo2017study,xiao2025moving,chemin2025xmesh}.
In their pressure formulation, Ngo and Huang~\cite{ngo2019adaptive}
advance the boundary nodes using Darcy's law and then solve the
pressure equation on the updated mesh.
Other approaches use the Wasserstein gradient-flow structure of the PME
\cite{otto2001geometry} to derive transport-based discretizations.
Lagrangian and variational schemes evolve the density through a flow map
\cite{carrillo2018lagrangian,duan2019numerical,liu2020lagrangian,cheng2025flow}.
Energetic variational schemes for nonlinear Fokker-Planck equations
preserve mass and dissipate energy, with numerical tests covering waiting
time in the PME \cite{duan2021structure}.
Adaptive time-stepping Lagrangian schemes have also been developed and
tested on one- and two-dimensional PME problems \cite{liu2026adaptive}.

Neural-network methods offer a mesh-free alternative for solving PDEs.
They include residual-based methods such as the deep
Galerkin method and physics-informed neural networks (PINNs)~\cite{sirignano2018dgm,raissi2019physics},
as well as variational and least-squares methods~\cite{yu2018deep,cai2020deep,kharazmi2021hp}.
The extreme learning machine (ELM) method and RFM combine fixed nonlinear
features in a linear output layer whose coefficients are the only
trainable parameters
\cite{huang2006extreme,rahimi2007random,rahimi2008weighted}. Their
physics-informed and local variants have also been applied to linear and
nonlinear PDEs
\cite{dwivedi2020physics,dong2021local}.
Neural PDE solvers can impose integral constraints through penalties in the loss
\cite{lin2022two,huang2027mass,kumar2026structure}.
An extension of the deep Galerkin method uses an exponential ansatz
with unit integral for the Fokker--Planck probability density~\cite{alaradi2022extensions}.
For conservative gradient flows, neural time-stepping schemes can preserve
discrete mass under periodic or no-flux boundary conditions by approximating
the flux with a neural network \cite{qiao2026structure}.
Piecewise approximations capture jumps in the solution or its derivatives
by representing the field separately in each subdomain and
coupling the two approximations through the prescribed jump conditions
\cite{zhu2023physics,chi2024random,lang2026perturbation}.
For free-boundary problems, the moving interface and the field in each
phase can be parameterized separately and coupled through the interface
conditions. This approach has been used for Stefan problems in PINN
formulations \cite{wang2021deep} and in RFM and ELM formulations
\cite{ren2025physics,lang2026predictor,liu2026pcelm}. Neural level-set
methods represent the moving interface implicitly \cite{shkolnikov2024deep}.
For the PME, the moving support boundary separates the positive-density
region from vacuum, where the pressure is zero.
Recent neural approaches to the PME include residual and weak variational
formulations for the quadratic equation \cite{wang2023neural}, neural
minimizing-movement and energetic variational schemes
\cite{park2023deep,hu2024energetic,lee2024deep}, and parameterized transport
methods for Wasserstein gradient flows
\cite{jin2025parameterized,zuo2026numerical}.
Other approaches use neural WENO smoothness indicators~\cite{kossaczka2022neural}
or dynamically rescaled PINNs for self-similar PME solutions~\cite{kavousanakis2026going}.

For the compactly supported PME solutions considered here, the density
may lose smoothness across the interface between the positivity set and
the vacuum region. For \(t>0\), the density is smooth in the
interior of the positivity set. For \(m>2\), however, its gradient
becomes unbounded as one approaches a regular, nondegenerate point of
the support boundary from within the positivity set. This loss of
regularity makes the density difficult to approximate accurately near
the interface with smooth neural basis functions over the background domain.
The position of the support boundary is unknown \textit{a priori}, and
Darcy's law relates its normal velocity to the density. At a regular,
nondegenerate boundary point, the normal velocity \(V_n\) is the negative
of the interior limit of \(m u^{m-2}\partial_n u\), where \(n\) is the
outward unit normal~\cite{vazquez2006porous}. For \(m=2\), this gives
\(V_n=-2\partial_n u\) with a finite interior normal derivative.
For \(1<m<2\), the coefficient \(m u^{m-2}\) diverges while
\(\partial_n u\) tends to zero. For \(m>2\), the coefficient tends to
zero while \(\lvert\partial_n u\rvert\) diverges. In either case, the
finite limit of the product can be difficult to evaluate accurately
from a smooth density approximation. Errors in the resulting normal
velocity can in turn affect the computed position of the support boundary.

Motivated by these considerations, we develop a pressure-driven RFM
least-squares framework for the coupled unknowns \((p,\Gamma)\), with the support
boundary \(\Gamma\) introduced as an augmented free boundary.
We parameterize \(p\) and \(\Gamma\) separately using RFM and train
only the output coefficients.
The evolving subdomain \(\Omega(t)\) together form the space-time domain
on which the pressure equation is posed. At each time, we approximate
the pressure within the subdomain \(\Omega(t)\).
Thus the approximation of the pressure need not resolve the jump in the normal
derivative of the zero-extended pressure at a moving free boundary where
the outward normal derivative of the pressure has a finite, nonzero limit
from the interior.
Darcy's law gives \(V_n=-\partial_n p\), where the finite one-sided
normal derivative \(\partial_n p\) equals the interior limit of
\(m u^{m-2}\partial_n u\).
For the standard PME, the pressure is \(p=\frac{m}{m-1}u^{m-1}\).
Under suitable regularity assumptions on the solution and free boundary,
its gradient has a finite interior trace, even when the density gradient
is unbounded~\cite{aronson1969regularity,caffarelli1987lipschitz,daskalopoulos1998regularity}.
By Darcy's law, this interior trace determines the normal velocity
of the same free boundary that defines the pressure domain.
The density is reconstructed through the inverse pressure
transformation. We further incorporate a
mass-normalization layer into the coupled pressure-free-boundary
representation. The numerical free boundary \(\Gamma_N(t)\) approximates
\(\Gamma(t)\) and encloses \(\Omega_N(t)\), the numerical counterpart of
the evolving support \(\Omega(t)\). The layer scales the interior pressure
so that the reconstructed density has the prescribed mass over \(\Omega_N(t)\).
Under the quadrature rule used for normalization, this mass identity holds
regardless of the errors in the computed pressure and free-boundary position.
For changes in support topology, we extend the coupled formulation by
treating the event time \(T^*\) as another augmented unknown.
A prescribed event condition evaluated at \(T^*\), the end of the current
stage, supplies the additional residual, so that the event time is
determined together with the pressure and the free boundary.
We use Gauss--Newton iterations to solve the resulting nonlinear
least-squares problem jointly for the output coefficients and,
when present, the event time. Barenblatt benchmarks in one to
three dimensions assess the approximation of the pressure, density, and free
boundary, together with discrete mass preservation. Further experiments cover the evolution of a
horseshoe-shaped support, waiting-time behavior, support merging in the
two-box problem, and hole filling for a spatially varying diffusion exponent.
Applications to two-dimensional capillary-driven diffusion and
three-dimensional anisotropic diffusion extend the tests beyond the standard
PME.

The remainder of this paper is organized as follows.
Section~\ref{sec:formulation} introduces the nonlinear degenerate diffusion
problem and its augmented pressure-free-boundary formulation.
Section~\ref{sec:methodology} develops the mass-preserving RFM approximation,
the Gauss-Newton least-squares solver, and the event-driven treatment of
topology changes.
Section~\ref{sec:pme_numerical_experiments} presents numerical experiments
for the PME, capillary-driven diffusion, and anisotropic diffusion.
Finally, Section~\ref{sec:conclusion} gives the conclusions.

\section{Problem formulation}
\label{sec:formulation}

Let $\mathcal D\subset\mathbb R^d$ be a bounded background computational domain chosen so that the evolving support remains compactly contained in $\mathcal D$ throughout the time interval $[0,T]$.
In the notation of~\eqref{eq:positivity_set_definition}, this gives
$\overline{\Omega(t)}\subset\mathcal D$ and hence $\Gamma(t)\subset\mathcal D$.
We denote the exterior vacuum region by
$\mathcal D_{\rm vac}(t)=\mathcal D\setminus\overline{\Omega(t)}$.
We consider the nonlinear degenerate diffusion problem
\begin{equation}
\label{eq:density_problem}
\begin{cases}
\partial_t u=\nabla\cdot\bigl(a(u)\nabla u\bigr),
& \boldsymbol{x}\in\mathcal D,\quad 0<t\le T,\\[1mm]
u(\boldsymbol{x},t)=0,
& \boldsymbol{x}\in\partial\mathcal D,\quad 0<t\le T,\\[1mm]
u(\boldsymbol{x},0)=u_0(\boldsymbol{x})\ge 0,
& \boldsymbol{x}\in\mathcal D .
\end{cases}
\end{equation}
Here $u$ is the density variable, $a(u)$ denotes the nonlinear diffusion coefficient, and the nonnegative initial data $u_0\in L^1(\mathcal D)\cap L^\infty(\mathcal D)$ are compactly supported in $\mathcal D$.
We consider nonnegative weak energy solutions satisfying
\[
u\in C([0,T];L^1(\mathcal D))
\cap L^\infty(\mathcal D\times(0,T)),
\qquad
\Phi(u)\in L^2(0,T;H_0^1(\mathcal D)),
\]
where $\Phi(u)=\int_0^u a(s)\,\mathrm ds$ is the diffusion potential~\cite{vazquez2006porous}.

We assume that the diffusion coefficient $a(u)$ is defined for $0\le u<u_*$, where $u_*\in(0,\infty]$, and that the density takes values in this interval. The diffusion coefficient satisfies
\begin{equation}
\label{eq:diffusion_coefficient_assumption}
a\in C([0,u_*))\cap C^1((0,u_*)),\qquad
a(0)=0,\qquad
a(u)>0\quad\text{for}\quad 0<u<u_*.
\end{equation}
We further assume that $a(s)/s\in L^1(0,\delta)$ for some $\delta\in(0,u_*)$. These conditions describe diffusion that degenerates at zero density and ensure that the pressure transformation introduced below is well defined at $u=0$. We define the pressure by
\begin{equation}
\label{eq:pressure_transform_general}
p=P(u):=\int_0^u \frac{a(s)}{s}\,\mathrm{d}s .
\end{equation}
The strictly increasing map $P$ satisfies $P(0)=0$, so $p$ and $u$ have the same positivity set $\Omega(t)$. We denote the inverse transformation by $U=P^{-1}$, giving $u=U(p)$.
We further define $A(p):=a(U(p))$. For the standard
PME~\eqref{eq:standard_pme}, $a(u)=m u^{m-1}$ gives $A(p)=(m-1)p$.

For $u>0$, the pressure transformation yields
$\nabla p=(a(u)/u)\nabla u$ and $\partial_t u=\nabla\cdot(u\nabla p)$.
Assuming sufficient smoothness in $\Omega(t)$, we obtain the pressure
equation in the positivity set by the chain rule with $P'(u)=a(u)/u$:
\begin{equation}
\label{eq:pressure_pde_general}
\partial_t p-A(p)\Delta p-|\nabla p|^2=0,
\qquad
\boldsymbol{x}\in\Omega(t),\quad 0<t\le T.
\end{equation}
The pressure equation is posed in the evolving positivity set $\Omega(t)$.
On its boundary $\Gamma(t)$, the vanishing density and the continuity
of the pressure imply $p=P(0)=0$.
At sufficiently regular points of $\Gamma(t)$, the normal velocity
satisfies the Darcy-type kinematic law $V_n=-\nabla p\cdot\boldsymbol{n}$~\cite{vazquez2006porous},
where $\boldsymbol{n}$ is the outward unit normal to $\Omega(t)$,
$V_n$ is the normal velocity of $\Gamma(t)$ in this direction.
Since the density and pressure vanish throughout $\mathcal D_{\rm vac}(t)$,
the exterior trace of $\partial_n p$ on $\Gamma(t)$ is zero.
The normal velocity of $\Gamma(t)$ is therefore determined solely by
the interior normal derivative of the pressure.
We now introduce the moving support boundary $\Gamma$ as an augmented
free boundary to be determined jointly with the pressure $p$.
The unknown pair $(p,\Gamma)$ satisfies the coupled system
\begin{equation}
\label{eq:pressure_augmented_free_boundary_system}
\begin{cases}
\partial_t p-A(p)\Delta p-|\nabla p|^2=0,
& \boldsymbol{x}\in\Omega(t),\quad 0<t\le T,\\[1mm]
p=0,
& \boldsymbol{x}\in\Gamma(t),\quad 0<t\le T,\\[1mm]
V_n+\nabla p\cdot\boldsymbol{n}=0,
& \boldsymbol{x}\in\Gamma(t),\quad 0<t\le T,\\[1mm]
p(\boldsymbol{x},0)=p_0(\boldsymbol{x})=P(u_0(\boldsymbol{x})),
& \boldsymbol{x}\in\Omega(0),\\[1mm]
\Gamma(0)=\Gamma_0=\partial\Omega(0).
\end{cases}
\end{equation}

\section{Methodology}
\label{sec:methodology}

In this section, we use RFM to separately approximate the pressure variable $p$
and the augmented free boundary $\Gamma$ in the coupled system
\eqref{eq:pressure_augmented_free_boundary_system}.
The numerical free boundary $\Gamma_N(t)$ determines the domain
$\Omega_N(t)$ in which we approximate the pressure $p_N$.
The coefficients of the two approximations are solved jointly
by nonlinear least squares.

\begin{figure}[htbp]
    \centering
    \includegraphics[width=0.98\linewidth]{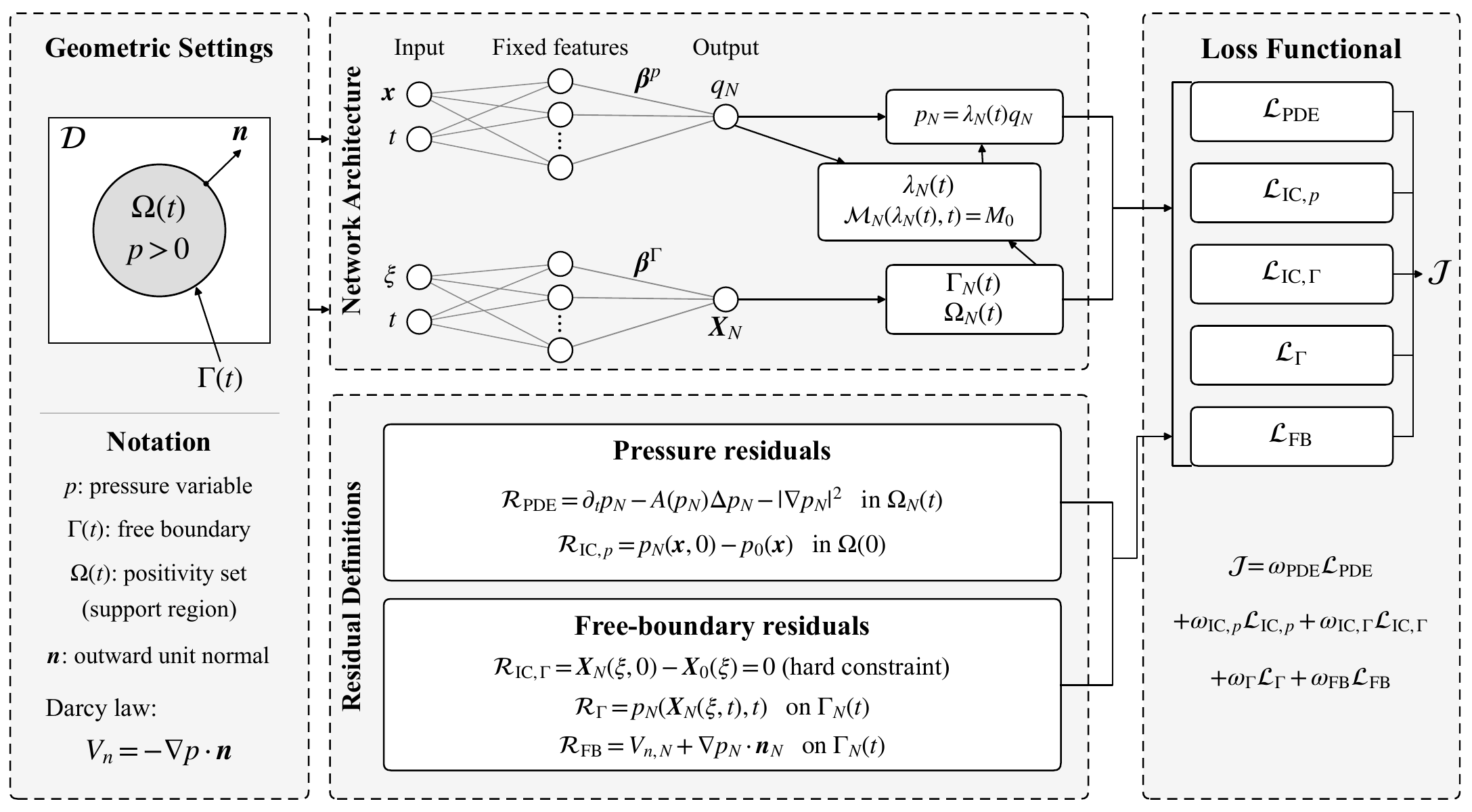}
    \caption{Schematic of the mass-preserving RFM framework for jointly computing the pressure and the free boundary.}
    \label{fig:pressure_free_boundary_elm_architecture}
\end{figure}

Figure~\ref{fig:pressure_free_boundary_elm_architecture} illustrates
the pressure and free-boundary approximations. We write the numerical
pressure as $p_N=\lambda_N(t)q_N$, where $q_N$ is the pressure trial
function. At each time $t$, the positive factor $\lambda_N(t)$ scales
$q_N$ so that the density reconstructed from $p_N$ integrates to the
prescribed initial mass $M_0$ over $\Omega_N(t)$.
After collocation discretization, we minimize the weighted least-squares
loss function jointly over the pressure and boundary coefficients by Gauss-Newton
iterations. For changes in support topology, we introduce the event time
$T^*$ as another scalar unknown and add the corresponding event residual
to the least-squares system.

\subsection{Approximation of the pressure and the augmented free boundary with mass preservation}
\label{subsec:mass_preserving_parametrization}

In the coupled free boundary system, the pressure $p$ and the
augmented free boundary $\Gamma$ are approximated separately by $p_N$
and $\Gamma_N$, respectively. The numerical boundary $\Gamma_N(t)$
determines the computational domain $\Omega_N(t)$. We now introduce a network structure that enforces mass
conservation as a hard constraint.
The prescribed initial mass is
\begin{equation}
\label{eq:initial_total_mass}
M_0=\int_{\Omega(0)}u_0(\boldsymbol{x})\,\mathrm d\boldsymbol{x}>0.
\end{equation}
An auxiliary trial function $q_N$ is parameterized by RFM as
\begin{equation}
\label{eq:pressure_pielm_approximation}
\begin{aligned}
q_N(\boldsymbol{x},t)
&=
\sum_{j=1}^{N_p}\beta_j^p
\sigma_p\!\left(\boldsymbol{w}_j^p\cdot(\boldsymbol{x},t)+b_j^p\right)
=
\boldsymbol{\phi}^p(\boldsymbol{x},t)^T\boldsymbol{\beta}^p,
\qquad \boldsymbol{x}\in\Omega_N(t),
\end{aligned}
\end{equation}
where $\sigma_p$ is a prescribed smooth activation function,
$\boldsymbol{\phi}^p$ collects the random feature functions, and
$\boldsymbol{\beta}^p=(\beta_1^p,\ldots,\beta_{N_p}^p)^T$ contains the
trainable output coefficients. The hidden parameters
$\boldsymbol{w}_j^p\in\mathbb R^{d+1}$ and $b_j^p\in\mathbb R$ are randomly
sampled and then fixed.

For the diffusion coefficient $a(u)$ introduced in
Section~\ref{sec:formulation}, define the mass function at each fixed
$t\in[0,T]$ by
\begin{equation}
\label{eq:mass_normalization_map}
\mathcal M_N(z,t)
=
\int_{\Omega_N(t)}
U\!\left(z[q_N(\boldsymbol{x},t)]_+\right)
\,\mathrm d\boldsymbol{x},
\end{equation}
where $U=P^{-1}$, $[s]_+=\max\{s,0\}$, and $z>0$ is a scalar variable
restricted to values for which the argument of $U$ lies in its domain
and the integral is finite. Assume that $q_N(\cdot,t)$ is positive on a set of positive
measure and that $M_0$ belongs to the range of $\mathcal M_N(\cdot,t)$.
Since $U$ is strictly increasing, the normalization factor
$\lambda_N(t)$ is uniquely defined by
\begin{equation}
\label{eq:implicit_mass_normalization}
\mathcal M_N(\lambda_N(t),t)=M_0,
\qquad \lambda_N(t)>0.
\end{equation}
The normalization factor $\lambda_N(t)$ is determined by the trial
function $q_N(\boldsymbol{x},t)$ and the computational domain $\Omega_N(t)$.
The numerical pressure and reconstructed density are then defined by
\begin{equation}
\label{eq:mass_preserving_pressure_representation}
p_N(\boldsymbol{x},t)=\lambda_N(t)q_N(\boldsymbol{x},t),
\qquad
u_N(\boldsymbol{x},t)=U\!\left([p_N(\boldsymbol{x},t)]_+\right),
\qquad \boldsymbol{x}\in\Omega_N(t).
\end{equation}
This representation satisfies
\begin{equation}
\label{eq:mass_preserving_identity}
\int_{\Omega_N(t)}
u_N(\boldsymbol{x},t)\,\mathrm d\boldsymbol{x}
=
\mathcal M_N(\lambda_N(t),t)
=
M_0.
\end{equation}
The continuous mass identity holds for every admissible choice of the
coefficients of the pressure variable and free boundary, independently
of the accuracy of either approximation. Mass conservation is therefore
imposed as a hard constraint in the pressure representation.

For the PME with $m>1$, the inverse pressure transformation is given
explicitly by $U(p)=((m-1)p/m)^{1/(m-1)}$. Define the auxiliary density $\widehat u_N(\boldsymbol{x},t)$ and
its total mass $\widehat M_N(t)$ by
\begin{equation}
\label{eq:auxiliary_density_pme}
\widehat u_N(\boldsymbol{x},t)
=
\left(\frac{m-1}{m}[q_N(\boldsymbol{x},t)]_+\right)^{\frac{1}{m-1}},
\qquad
\widehat M_N(t)
=
\int_{\Omega_N(t)}
\widehat u_N(\boldsymbol{x},t)\,\mathrm d\boldsymbol{x}.
\end{equation}
For $0<\widehat M_N(t)<\infty$, the normalization factor and reconstructed
density have the explicit forms
\begin{equation}
\label{eq:explicit_mass_normalization_pme}
\lambda_N(t)
=
\left(\frac{M_0}{\widehat M_N(t)}\right)^{m-1},
\qquad
u_N(\boldsymbol{x},t)
=
\frac{M_0}{\widehat M_N(t)}
\widehat u_N(\boldsymbol{x},t).
\end{equation}
With exact spatial integration, the construction satisfies the
continuous mass identity \eqref{eq:mass_preserving_identity}.
In computations, we evaluate the auxiliary mass $\widehat M_N(t)$
by quadrature over $\Omega_N(t)$ and use this value in
\eqref{eq:explicit_mass_normalization_pme} to compute $\lambda_N(t)$.
Under the same quadrature rule, the discrete mass of the reconstructed
density therefore equals $M_0$ in exact arithmetic.

The numerical free boundary is represented by a time-dependent geometric
parametrization
\begin{equation}
\label{eq:abstract_free_boundary_approximation}
\Gamma_N(t)
=
\left\{
\boldsymbol{X}_N(\xi,t;\boldsymbol{\beta}^{\Gamma})
:\ \xi\in\mathcal I
\right\},
\end{equation}
where $\xi$ belongs to a parameter set $\mathcal I$ appropriate to the
chosen geometry. The geometric degrees of freedom are parameterized by
RFM, with trainable output coefficients $\boldsymbol{\beta}^{\Gamma}$.
At each time $t$, the mapping $\boldsymbol{X}_N(\cdot,t)$ determines the
spatial computational domain $\Omega_N(t)$. Over the time interval,
$(\boldsymbol{X}_N(\xi,t),t)$ describes the lateral boundary of the
computational space-time domain. The specific form of $\boldsymbol{X}_N$
depends on the geometry considered in each numerical example.
We extend the numerical pressure and reconstructed density by zero
outside $\Omega_N(t)$.

The trainable coefficients are collected into the joint vector
$\boldsymbol{\beta}=(\boldsymbol{\beta}^p,\boldsymbol{\beta}^{\Gamma})$.
Although $q_N$ and $\Gamma_N$ are parameterized separately, the
normalization factor $\lambda_N(t)$ depends on $\boldsymbol{\beta}^p$
through $q_N$ and on $\boldsymbol{\beta}^{\Gamma}$ through the
integration domain $\Omega_N(t)$ determined by $\Gamma_N(t)$.
Thus the normalized pressure $p_N=\lambda_N(t)q_N$ depends on the
output coefficients of both the pressure network and the free-boundary
network. Substituting $(p_N,\Gamma_N)$ into
\eqref{eq:pressure_augmented_free_boundary_system} gives the coupled
residual system in Section~\ref{subsec:residual_loss_gn}, which is
generally nonlinear in $\boldsymbol{\beta}$.

\begin{remark}[Standard pressure RFM representation]
\label{rem:standard_pressure_elm}
In the standard representation, RFM approximates the pressure directly as
\begin{equation}
\label{eq:standard_pressure_pielm_approximation}
p_N^{\mathrm{std}}(\boldsymbol{x},t)
=\boldsymbol{\phi}^p(\boldsymbol{x},t)^T\boldsymbol{\beta}^p.
\end{equation}
We solve for the pressure and free-boundary coefficients jointly
without mass normalization. We use this representation as the baseline for comparison
in Section~\ref{sec:barenblatt_benchmarks}.
\end{remark}

\begin{remark}[Pressure and density in the exterior vacuum region]
\label{rem:vacuum_region_representation}
For the compactly supported solutions considered here, the pressure and
density are identically zero in the exterior vacuum. We therefore extend
the pressure and reconstructed density by zero outside the numerical
support $\Omega_N(t)$. In the Barenblatt test in
Table~\ref{tab:app_two_phase_errors}, we compare this formulation with
one that also solves for the exterior density using a separate RFM
representation. Since both the density and the pressure are smooth up to
the support boundary from the vacuum side, we can solve for the exterior
density directly without introducing a pressure variable there.
At the final time, the two formulations give nearly identical relative
$L^2$ errors for the pressure and density in the interior. Accordingly,
in our main formulation we parameterize and solve for the pressure $p$
only on the numerical support $\Omega_N(t)$.
\end{remark}

\subsection{Least-squares formulation}
\label{subsec:residual_loss_gn}

Let $\boldsymbol{n}_N(\xi,t)$ and $V_{n,N}(\xi,t)$ denote the numerical
outward unit normal and normal velocity of $\Gamma_N(t)$, respectively,
and let $\boldsymbol{X}_0(\xi)$ denote the prescribed initial
free-boundary position. Substituting $(p_N,\Gamma_N)$ into
\eqref{eq:pressure_augmented_free_boundary_system} gives the residuals
\begin{subequations}
\label{eq:continuous_residual_definitions}
\begin{align}
\mathcal R_{\rm PDE}(\boldsymbol{x},t)
&=\partial_t p_N-A(p_N)\Delta p_N-|\nabla p_N|^2,
&&\boldsymbol{x}\in\Omega_N(t),
\label{eq:residual_pde_general}\\
\mathcal R_{{\rm IC},p}(\boldsymbol{x})
&=p_N(\boldsymbol{x},0)-p_0(\boldsymbol{x}),
&&\boldsymbol{x}\in\Omega(0),
\label{eq:residual_initial_pressure}\\
\mathcal R_{{\rm IC},\Gamma}(\xi)
&=\boldsymbol{X}_N(\xi,0)-\boldsymbol{X}_0(\xi),
&&\xi\in\mathcal I,
\label{eq:residual_initial_geometry}\\
\mathcal R_{\Gamma}(\xi,t)
&=p_N(\boldsymbol{X}_N(\xi,t),t),
&&\xi\in\mathcal I,
\label{eq:residual_boundary_pressure}\\
\mathcal R_{\rm FB}(\xi,t)
&=V_{n,N}(\xi,t)
+\nabla p_N(\boldsymbol{X}_N(\xi,t),t)\cdot\boldsymbol{n}_N(\xi,t),
&&\xi\in\mathcal I,
\label{eq:residual_free_boundary_motion}
\end{align}
\end{subequations}
where $p_0=P(u_0)$ and the time-dependent residuals are defined for
$0<t\le T$. We impose the initial free-boundary position
$\boldsymbol{X}_N(\xi,0)=\boldsymbol{X}_0(\xi)$ as a hard constraint
through the network architecture.
We determine the pressure and free-boundary coefficients by jointly
minimizing the weighted least-squares functional
\begin{equation}
	\label{eq:continuous_least_squares_functional}
	\begin{aligned}
		\mathcal J(\boldsymbol{\beta}^p,\boldsymbol{\beta}^{\Gamma})
		&= \frac{\omega_{\rm PDE}}{2}
		\int_0^T\!\int_{\Omega_N(t)}
		|\mathcal R_{\rm PDE}|^2\,\mathrm d\boldsymbol{x}\,\mathrm dt \\
		&\quad + \frac{\omega_{{\rm IC},p}}{2}
		\int_{\Omega(0)} |\mathcal R_{{\rm IC},p}|^2\,\mathrm d\boldsymbol{x}
		+ \frac{\omega_{{\rm IC},\Gamma}}{2}
		\int_{\Gamma_0} |\mathcal R_{{\rm IC},\Gamma}|^2\,\mathrm dS \\
		&\quad + \frac{\omega_{\Gamma}}{2}
		\int_0^T\!\int_{\Gamma_N(t)}
		|\mathcal R_{\Gamma}|^2\,\mathrm dS\,\mathrm dt
		+ \frac{\omega_{\rm FB}}{2}
		\int_0^T\!\int_{\Gamma_N(t)}
		|\mathcal R_{\rm FB}|^2\,\mathrm dS\,\mathrm dt .
	\end{aligned}
\end{equation}
The weights $\omega_k$ balance the scales of the five residuals in
\eqref{eq:continuous_residual_definitions}, following the rescaling
principle in RFM~\cite{chen2022bridging}.
For $0<t\le T$, we evaluate the PDE residual at collocation points
$(\boldsymbol{x}_i,t_i)$ with $\boldsymbol{x}_i\in\Omega_N(t_i)$.
Both boundary residuals use the same points
$\boldsymbol{X}_N(\xi_j,t_j^\Gamma)$ on $\Gamma_N(t_j^\Gamma)$. At $t=0$, we evaluate the initial pressure
residual at $\boldsymbol{x}_i^0\in\Omega(0)$. The discrete loss is defined as
\begin{equation}
	\label{eq:discrete_least_squares_terms}
	\begin{aligned}
		\mathcal L_N(\boldsymbol{\beta})
		&= \frac{\omega_{\rm PDE}}{2N_{\rm PDE}}
		\sum_{i=1}^{N_{\rm PDE}}
		|\mathcal R_{\rm PDE}(\boldsymbol{x}_i,t_i)|^2 \\
		&\quad + \frac{\omega_{{\rm IC},p}}{2N_{{\rm IC},p}}
		\sum_{i=1}^{N_{{\rm IC},p}}
		|\mathcal R_{{\rm IC},p}(\boldsymbol{x}_i^0)|^2 \quad + \frac{\omega_{{\rm IC},\Gamma}}{2N_{{\rm IC},\Gamma}}
		\sum_{j=1}^{N_{{\rm IC},\Gamma}}
		|\mathcal R_{{\rm IC},\Gamma}(\xi_j^0)|^2 \\
		&\quad + \frac{\omega_\Gamma}{2N_\Gamma}
		\sum_{j=1}^{N_\Gamma}
		|\mathcal R_\Gamma(\xi_j,t_j^\Gamma)|^2 \quad + \frac{\omega_{\rm FB}}{2N_\Gamma}
		\sum_{j=1}^{N_\Gamma}
		|\mathcal R_{\rm FB}(\xi_j,t_j^\Gamma)|^2 .
	\end{aligned}
\end{equation}
The initial geometry term vanishes because the network enforces
$\boldsymbol{X}_N(\xi,0)=\boldsymbol{X}_0(\xi)$ for all
$\xi\in\mathcal I$. 
We minimize the discrete loss
$\mathcal L_N(\boldsymbol{\beta})$
jointly in $\boldsymbol{\beta}^p$ and $\boldsymbol{\beta}^{\Gamma}$
by Gauss-Newton iterations with adaptive SVD truncation. At iteration $k$, let $\mathbf R_k$ and $\mathbf J_k$
denote the residual vector and its analytic Jacobian at
$\boldsymbol{\beta}^{(k)}$. The Jacobian includes the dependence of the
mass normalization on both coefficient blocks. The linear least-squares
subproblem and coefficient update are
\begin{equation}
\label{eq:gn_iteration}
\begin{aligned}
&\min_{\delta\boldsymbol{\beta}}
\left\|\mathbf J_k\delta\boldsymbol{\beta}+\mathbf R_k\right\|_2^2,
\\
&\boldsymbol{\beta}^{(k+1)}
=\boldsymbol{\beta}^{(k)}
+\alpha_k\,\delta\boldsymbol{\beta}^{(k)}.
\end{aligned}
\end{equation}

The Jacobian rows for the zero-pressure condition
\eqref{eq:residual_boundary_pressure} and Darcy's law
\eqref{eq:residual_free_boundary_motion} follow from the chain rule
at the point $\boldsymbol{X}_N(\xi,t)$ on the numerical free boundary.
We compute the correction $\delta\boldsymbol{\beta}^{(k)}$ using a
relative SVD cutoff adjusted to the current residual norm and select
$\alpha_k\in(0,1]$ by backtracking to decrease $\mathcal L_N$.

For the background collocation points $(\boldsymbol{x}_i,t_i)$, we draw
$\boldsymbol{x}_i$ at random in the fixed spatial domain $\mathcal D$. After each Gauss-Newton step,
we use the updated free boundary $\Gamma_N(t_i)$ to retain only those
points in $\Omega_N(t_i)$ for the PDE residual. If the computed pressure at an interior collocation point is nonpositive,
we set the PDE residual at that point and the corresponding Jacobian row
to zero. We evaluate
the initial and free-boundary residuals at all their respective
collocation points.

On each updated domain $\Omega_N(t)$, we use a Gaussian quadrature
rule with $n_Q(t)$ nodes $\boldsymbol{x}_\ell^Q(t)$ and weights $w_\ell^Q(t)$.
For the constant-exponent PME, we approximate the auxiliary mass
in \eqref{eq:auxiliary_density_pme} by
\[
\sum_{\ell=1}^{n_Q(t)} w_\ell^Q(t)\,
\widehat u_N(\boldsymbol{x}_\ell^Q(t),t)
\]
and use this value for $\widehat M_N(t)$ in
\eqref{eq:explicit_mass_normalization_pme} to compute $\lambda_N(t)$.
For a general diffusion law, we apply the quadrature rule to the mass
constraint \eqref{eq:implicit_mass_normalization}.

\subsection{Event-driven topology changes}
\label{subsec:event_topology_changes}

We propose an event-driven formulation for topology changes by introducing
the event time $T^*$ as an additional scalar augmented unknown in the coupled
pressure-free-boundary system
\eqref{eq:pressure_augmented_free_boundary_system}.
After parametrization, $T^*$ is determined
jointly with the coefficient vectors $\boldsymbol{\beta}^p$ and
$\boldsymbol{\beta}^{\Gamma}$. The evolution is computed in stages, with
the boundary representation reconstructed at each event.
We use this additional unknown for problems involving topology changes;
for problems without topology changes, the terminal time is prescribed
and the formulation in Section~\ref{subsec:residual_loss_gn} applies.

Let $t_s$ denote the initial time of a stage, and let $p_s$ and $\Gamma_s$
be its prescribed initial pressure and free boundary. A scalar event
functional $\mathcal E$ specifies the terminal condition at the unknown
time $T^*>t_s$. We seek $(p,\Gamma,T^*)$ satisfying
\begin{equation}
\label{eq:event_augmented_system}
\begin{cases}
\partial_t p-A(p)\Delta p-|\nabla p|^2=0,
& \boldsymbol{x}\in\Omega(t),\quad t_s<t<T^*,\\[1mm]
p=0,
& \boldsymbol{x}\in\Gamma(t),\quad t_s<t<T^*,\\[1mm]
V_n+\nabla p\cdot\boldsymbol n=0,
& \boldsymbol{x}\in\Gamma(t),\quad t_s<t<T^*,\\[1mm]
p(\boldsymbol{x},t_s)=p_s(\boldsymbol{x}),
& \boldsymbol{x}\in\Omega(t_s),\\[1mm]
\Gamma(t_s)=\Gamma_s,\\[1mm]
\mathcal E\!\left(p(\cdot,T^*),\Gamma(T^*),T^*\right)=0.
\end{cases}
\end{equation}
The event equation $\mathcal E=0$ supplies one additional scalar relation
among the terminal pressure $p(\cdot,T^*)$, the free boundary $\Gamma(T^*)$,
and the unknown event time $T^*$. The pressure and free-boundary equations are thus
posed on a space-time domain whose terminal time is part of the solution.
For two Barenblatt supports, Table~\ref{tab:app_contact_errors} reports
the errors in the time and location of first contact.

Let $\mathcal L_N(\boldsymbol{\beta};T^*)$ denote the discrete loss
in \eqref{eq:discrete_least_squares_terms} evaluated on the current
stage $[t_s,T^*]$ with initial data $(p_s,\Gamma_s)$. Adding the
event condition gives the augmented loss
\begin{equation}
\label{eq:event_augmented_loss}
\widetilde{\mathcal L}_N(\boldsymbol{\beta},T^*)
=
\mathcal L_N(\boldsymbol{\beta};T^*)
+\frac{\omega_T}{2}
 \left|\mathcal E\!\left(p_N(\cdot,T^*),\Gamma_N(T^*),T^*\right)\right|^2,
\end{equation}
where $\omega_T$ is the weight of the event term. If the boundary
parametrization enforces the event condition exactly, this term
vanishes and $T^*$ is determined through the stage loss.

At each iteration, we update the event time and the pressure and
free-boundary coefficients jointly. The current event-time estimate
$T_N^*$ and the updated free boundary $\Gamma_N(t)$ together determine
the space-time domain for the next iteration, with $t_s<t<T_N^*$ and
$\boldsymbol{x}\in\Omega_N(t)$. After convergence, the pressure at
$T_N^*$ and the reconstructed free boundary provide the initial data
for the next stage.

\section{Numerical Experiments}
\label{sec:pme_numerical_experiments}

This section evaluates the accuracy of the pressure, reconstructed
density, and free boundary, together with mass preservation.

For each field variable $\chi\in\{p,u\}$,
let $\chi_N$ and $\chi_{\mathrm{ref}}$ denote its numerical
approximation and reference solution, respectively.
On an independent space-time test set
$\mathcal T_\chi=\{z_i\}_{i=1}^{N_\chi}$, with
$z_i=(\boldsymbol{x}_i,t_i)$ and positive evaluation weights
$\omega_i$, define the sampled norms of a function $v$ by
\[
\|v\|_{k,\mathcal T_\chi}
=
\left(
\sum_{i=1}^{N_\chi}\omega_i|v(z_i)|^k
\right)^{1/k}
\quad (k=1,2),
\qquad
\|v\|_{\infty,\mathcal T_\chi}
=
\max_{1\le i\le N_\chi}|v(z_i)|.
\]
We use $\omega_i=1/N_\chi$ for sample averages and independent
quadrature weights for integral-based $L^1$ and $L^2$ errors.
For $k\in\{1,2,\infty\}$, the absolute and relative errors are
\begin{equation}
\label{eq:numerical_error_definitions}
E_{k,\mathrm{abs}}^\chi
=\|\chi_N-\chi_{\mathrm{ref}}\|_{k,\mathcal T_\chi},
\qquad
E_{k,\mathrm{rel}}^\chi
=\frac{E_{k,\mathrm{abs}}^\chi}{\|\chi_{\mathrm{ref}}\|_{k,\mathcal T_\chi}}.
\end{equation}
For integral-based errors, we use the analytic reference norm in the
denominator when available. Unless otherwise specified, we evaluate
pressure and density errors over $\Omega(t)\cup\Omega_N(t)$ at the
prescribed test times, extending each field by zero outside its domain
to account for support mismatch. At a fixed time $T$, we denote these
errors by $E_{k,\mathrm{abs}}^\chi(T)$ and $E_{k,\mathrm{rel}}^\chi(T)$.

Let $\Gamma_{\mathrm{ref}}(t)=\partial\Omega(t)$ denote the reference
free boundary, and let $\Gamma_N(t)$ be the numerical boundary
defined by \eqref{eq:abstract_free_boundary_approximation}.
For nonempty compact boundaries, we measure their geometric
discrepancy by the symmetric Hausdorff distance
\begin{equation}
\label{eq:free_boundary_hausdorff_error}
e_\Gamma(t)
=\max\left\{
\sup_{\boldsymbol{x}\in\Gamma_N(t)}
\operatorname{dist}\bigl(\boldsymbol{x},\Gamma_{\mathrm{ref}}(t)\bigr),
\sup_{\boldsymbol{y}\in\Gamma_{\mathrm{ref}}(t)}
\operatorname{dist}\bigl(\boldsymbol{y},\Gamma_N(t)\bigr)
\right\},
\end{equation}
where $\operatorname{dist}(\boldsymbol{x},B)
=\inf_{\boldsymbol{y}\in B}|\boldsymbol{x}-\boldsymbol{y}|$.
At a prescribed time $T$, the absolute and relative boundary errors are
\begin{equation}
\label{eq:free_boundary_fixed_time_errors}
E_{\infty,\mathrm{abs}}^\Gamma(T)=e_\Gamma(T),
\qquad
E_{\infty,\mathrm{rel}}^\Gamma(T)=\frac{e_\Gamma(T)}{L_*},
\end{equation}
where $L_*=\operatorname{diam}\Omega(0)>0$ is the fixed reference
length for the bounded-support benchmarks.
At the prescribed evaluation times $t_1,\ldots,t_{N_t}\in[0,T]$,
we approximate $e_\Gamma(t_j)$ using independent boundary samples.
The root-mean-square error $E_{2,\mathrm{abs}}^\Gamma$ and maximum
error $E_{\infty,\mathrm{abs}}^\Gamma$ over these times are
\begin{equation}
\label{eq:free_boundary_time_errors}
E_{2,\mathrm{abs}}^\Gamma([0,T])
=\left(\frac{1}{N_t}\sum_{j=1}^{N_t}e_\Gamma(t_j)^2\right)^{1/2},
\qquad
E_{\infty,\mathrm{abs}}^\Gamma([0,T])
=\max_{1\le j\le N_t}e_\Gamma(t_j).
\end{equation}
The relative errors are $E_{k,\mathrm{rel}}^\Gamma([0,T])
=E_{k,\mathrm{abs}}^\Gamma([0,T])/L_*$ for $k\in\{2,\infty\}$.
If a reference transition time $T_{\mathrm{ref}}^*$ is available, the
absolute timing error is defined as $e_{T^*}=|T_N^*-T_{\mathrm{ref}}^*|$.
For $T_{\mathrm{ref}}^*\ne0$, we define the relative timing error as
$E_{\mathrm{rel}}^{T^*}=e_{T^*}/|T_{\mathrm{ref}}^*|$.

We compare the mass of the numerical density $u_N$ with the initial
mass $M_0$ defined in \eqref{eq:initial_total_mass}. Let $Q$ be the
spatial quadrature used for normalization and $Q'$ an independent,
refined quadrature. At each evaluation time $t_j$, the discrete mass is
\begin{equation}
\label{eq:numerical_discrete_mass}
M_\eta(t_j)
=\sum_{i=1}^{n_\eta(t_j)}
  w_i^\eta(t_j)\,u_N(\boldsymbol{x}_i^\eta(t_j),t_j),
\qquad \eta\in\{Q,Q'\},
\end{equation}
where $\boldsymbol{x}_i^\eta(t_j)$ and $w_i^\eta(t_j)$ are the nodes
and weights of rule $\eta$ on $\Omega_N(t_j)$. For mass-conserving
models, the mass-normalization layer imposes $M_Q(t_j)=M_0$.
We evaluate $M_{Q'}(t_j)$ using the same numerical density and the
normalization factor obtained with $Q$.

At the evaluation times $0=t_1<\cdots<t_{N_t}=T$, let
$e_{\eta,j}=(M_\eta(t_j)-M_0)/M_0$. The time-averaged relative
$L^2$ mass error is
\begin{equation}
\label{eq:time_relative_mass_error}
E_{2,\mathrm{rel}}^{M,\eta}([0,T])
=\left[
  \frac{1}{T}\sum_{j=1}^{N_t-1}
  \frac{t_{j+1}-t_j}{2}
  \left(e_{\eta,j}^2+e_{\eta,j+1}^2\right)
 \right]^{1/2},
\qquad \eta\in\{Q,Q'\}.
\end{equation}

\subsection{Barenblatt benchmarks}
\label{sec:barenblatt_benchmarks}

We use the Barenblatt solution to assess the accuracy of the pressure,
density, and free boundary. We also evaluate mass conservation with
the normalization quadrature and with an independent, refined quadrature.
For the $d$-dimensional Barenblatt benchmark, the exact density is given by
\cite{barenblatt1952some}
\begin{equation}
\label{eq:barenblatt_density_general}
u(\boldsymbol{x},t)
=
(t+1)^{-\alpha}
\left[
C-C_B\frac{|\boldsymbol{x}|^2}{(t+1)^{2\beta}}
\right]_+^{\frac{1}{m-1}},
\qquad \boldsymbol{x}\in\mathbb R^d,
\end{equation}
where
\[
\alpha=\frac{d}{d(m-1)+2},
\qquad
\beta=\frac{\alpha}{d},
\qquad
C_B=\frac{\beta(m-1)}{2m},
\qquad C>0.
\]
The initial condition is given by
\eqref{eq:barenblatt_density_general} at $t=0$.
To assess the effect of incorporating mass conservation into the
pressure representation, we compare two formulations. We call the
direct parameterization of $p_N$ by
\eqref{eq:standard_pressure_pielm_approximation}, without mass
normalization, \emph{standard}, and the representation
$p_N=\lambda_N(t)q_N$ in
\eqref{eq:mass_preserving_pressure_representation}, with $\lambda_N$
given by \eqref{eq:explicit_mass_normalization_pme}, \emph{mass-preserving}.

In two and three dimensions, the mass-preserving Barenblatt
benchmarks use $N_p=800$ and $3000$ pressure basis functions, respectively.
RFM approximates the radius
using $N_R=500$ and $3000$ basis functions, respectively.

\medskip
\noindent\textbf{Case 1. One-dimensional case.}
\label{sec:barenblatt_1d}

We take $d=1$, $C=1$, and $m\in\{1.5,3,6,9\}$ and compare the two
representations at $T=3$. The mass-preserving runs shown up to $T=10$
use 500 pressure basis functions and 100 per free boundary.
The pressure is approximated on the computational interval
$\Omega_N(t)=(s_1(t),s_2(t))$, with the support boundary $\{s_1(t),s_2(t)\}$
treated as an augmented free boundary following
\eqref{eq:pressure_augmented_free_boundary_system}.

For the Barenblatt profile \eqref{eq:barenblatt_density_general}, the density
behaves as $u\sim c(t)\delta^{1/(m-1)}$ as the distance $\delta$ to the
free boundary tends to zero from within the support.
For $m=1.5$, the density gradient tends to zero at the boundary,
whereas $u^{m-2}$ becomes unbounded as $u\to0^+$.
For $m>2$, the density gradient becomes unbounded, with a decreasing boundary
regularity exponent $1/(m-1)$ as $m$ increases.
These choices therefore test the method across different degrees
of density regularity. The reconstructed density is nonnegative
by construction through $u_N=U([p_N]_+)$ in
\eqref{eq:mass_preserving_pressure_representation}.

\begin{figure}[htb!]
\begin{center}
\mbox{%
\makebox[0.245\textwidth][c]{$m=1.5$}%
\makebox[0.245\textwidth][c]{$m=3$}%
\makebox[0.245\textwidth][c]{$m=6$}%
\makebox[0.245\textwidth][c]{$m=9$}%
}
\\[0.3em]
\mbox{%
\includegraphics[width=0.245\textwidth]{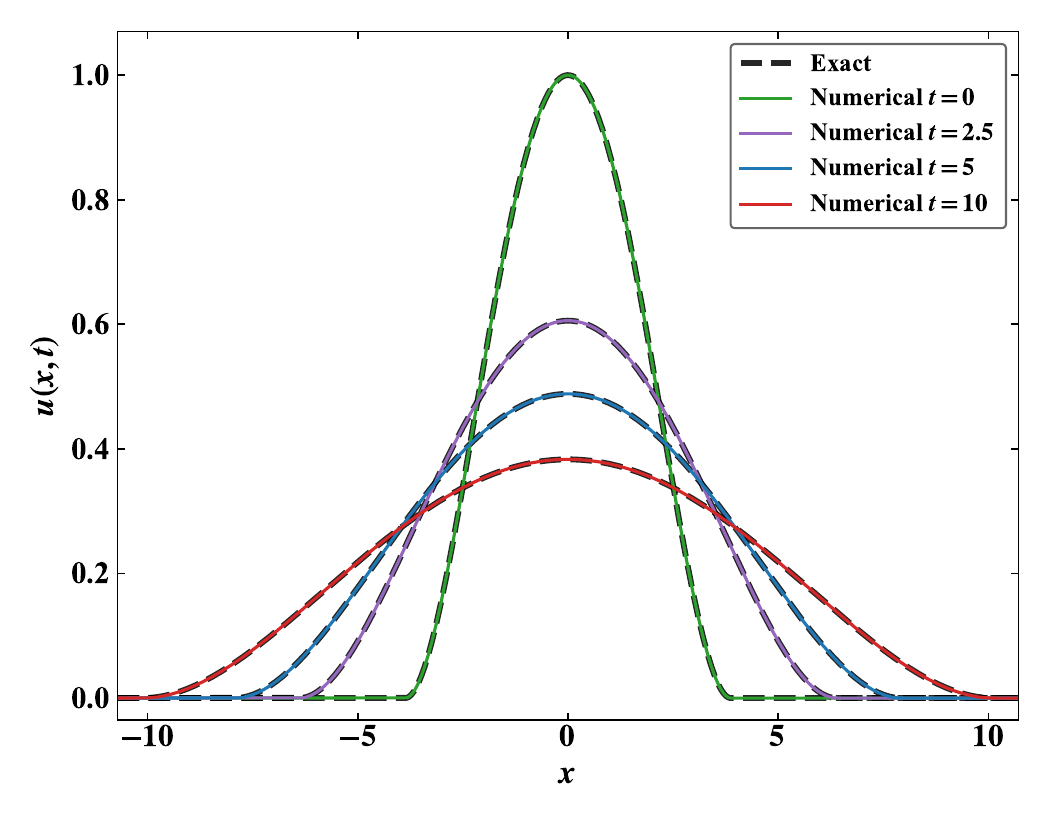}%
\includegraphics[width=0.245\textwidth]{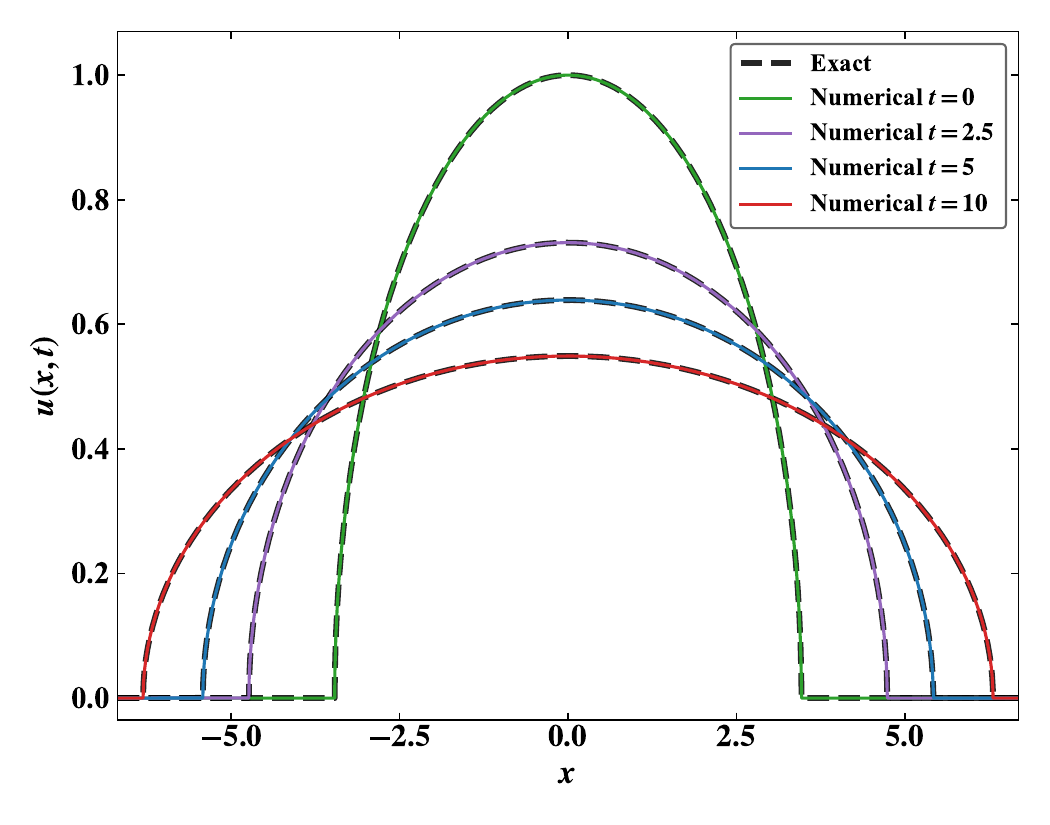}%
\includegraphics[width=0.245\textwidth]{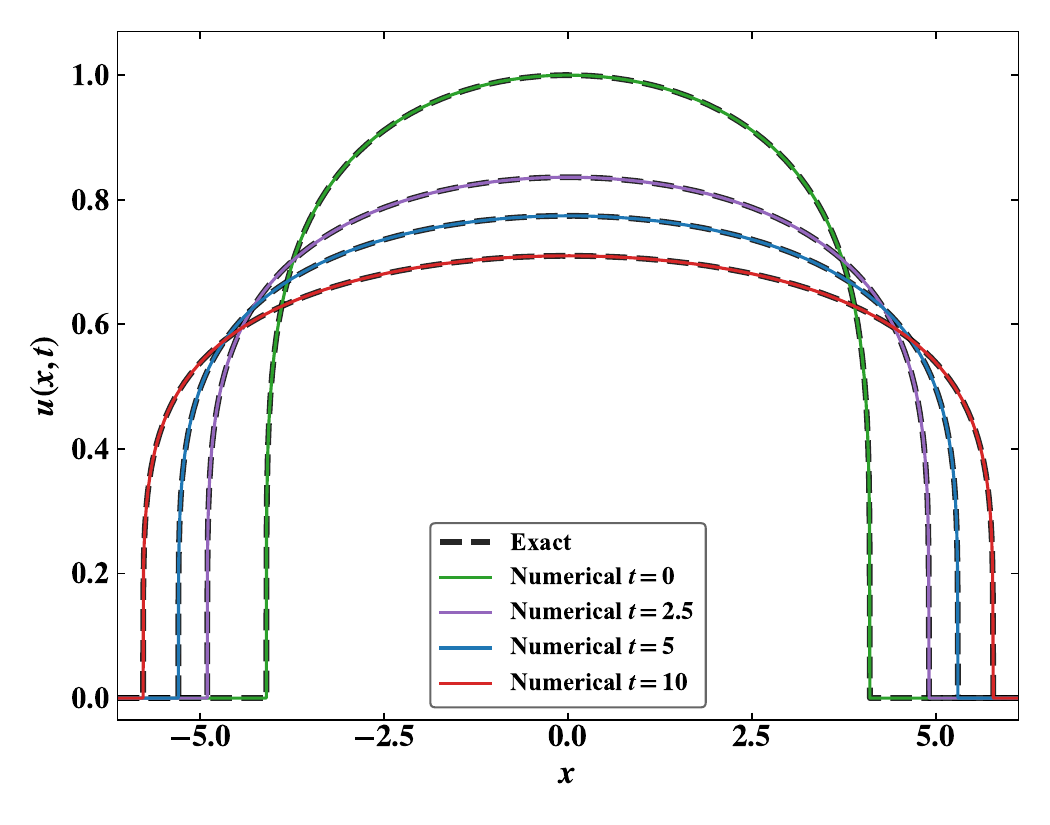}%
\includegraphics[width=0.245\textwidth]{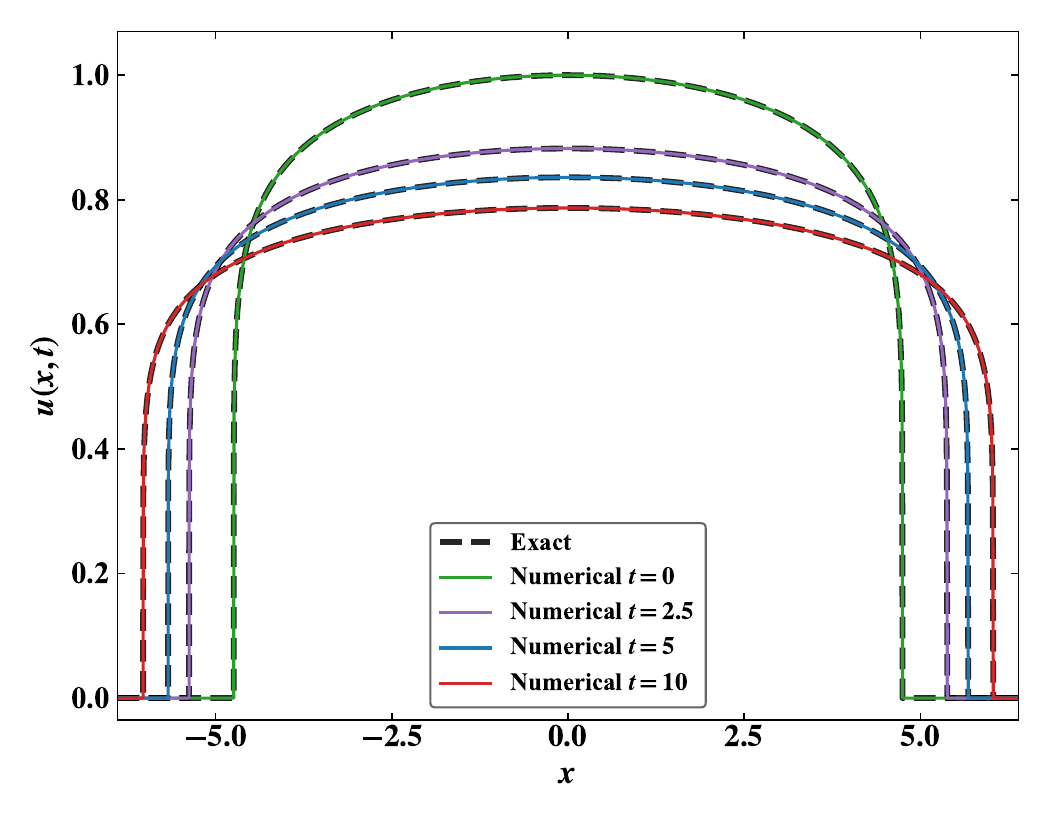}%
}
\end{center}
\vskip-10pt
\caption{Density comparisons for the one-dimensional Barenblatt problem.}
\label{fig:barenblatt_1d_density_compare_t10}
\end{figure}

\begin{figure}[htb!]
\centering
{\small
\makebox[.25\linewidth]{(a) Right boundary}%
\makebox[.25\linewidth]{(b) Endpoint error}%
\makebox[.25\linewidth]{(c) Pressure error}%
\makebox[.25\linewidth]{(d) Density error}}\\[2pt]
\includegraphics[width=.25\linewidth]{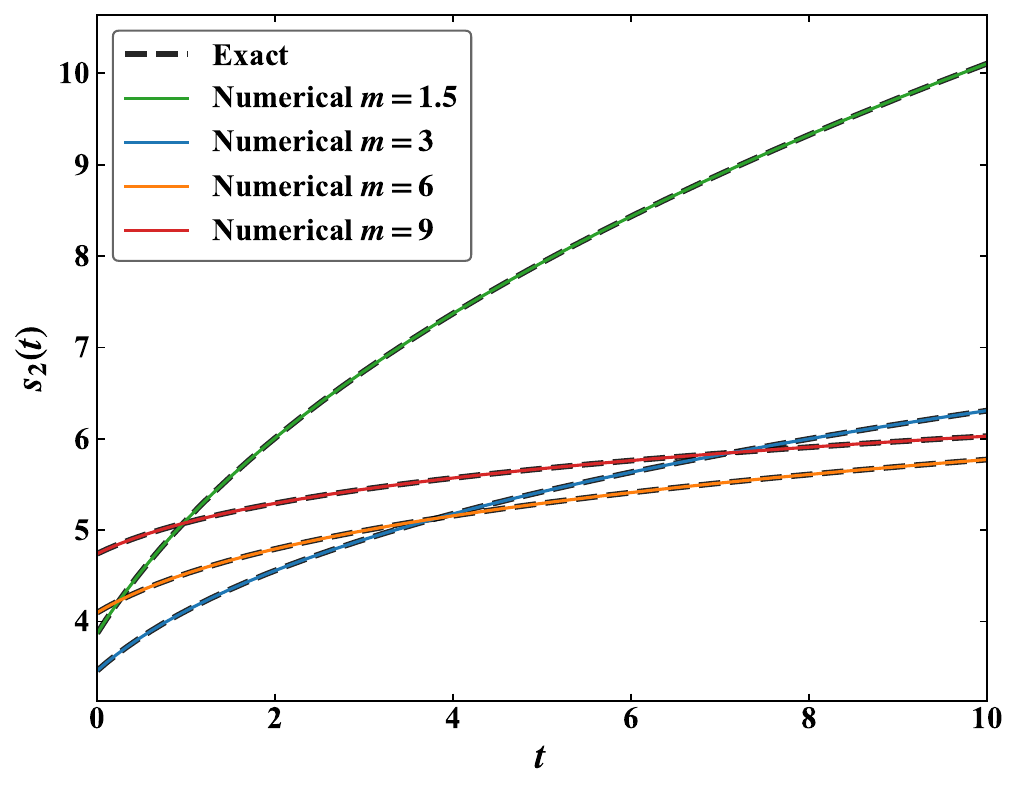}%
\includegraphics[width=.25\linewidth]{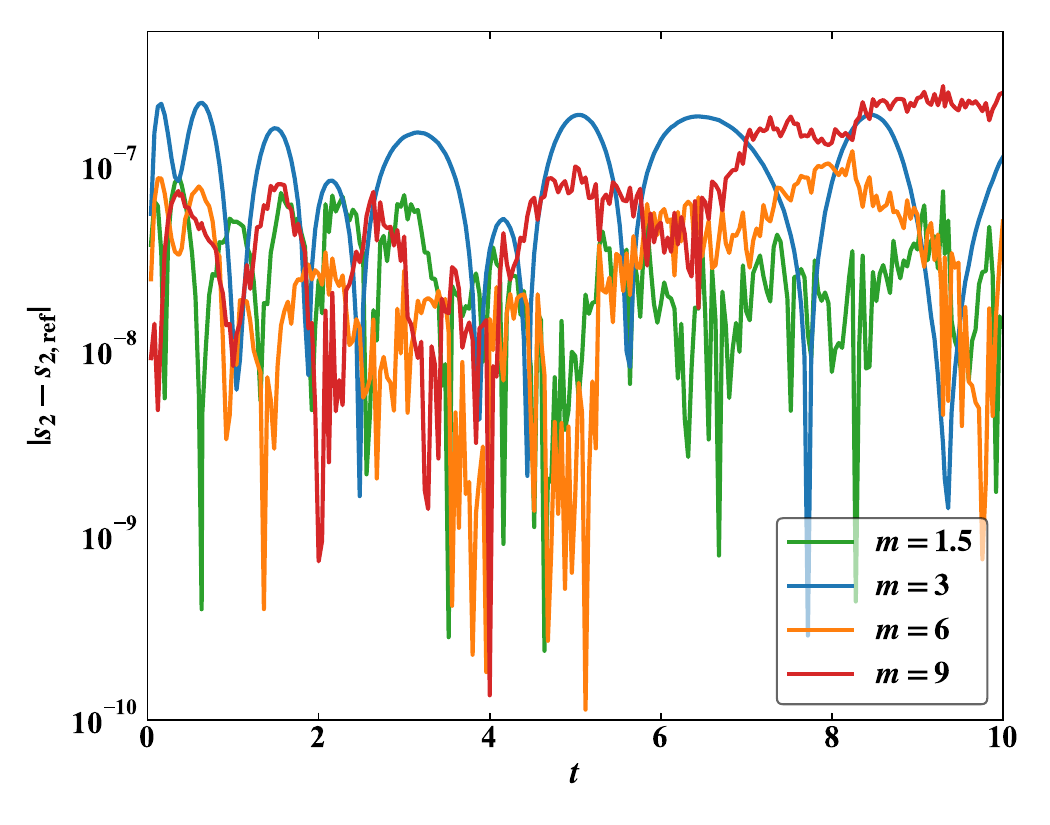}%
\includegraphics[width=.25\linewidth]{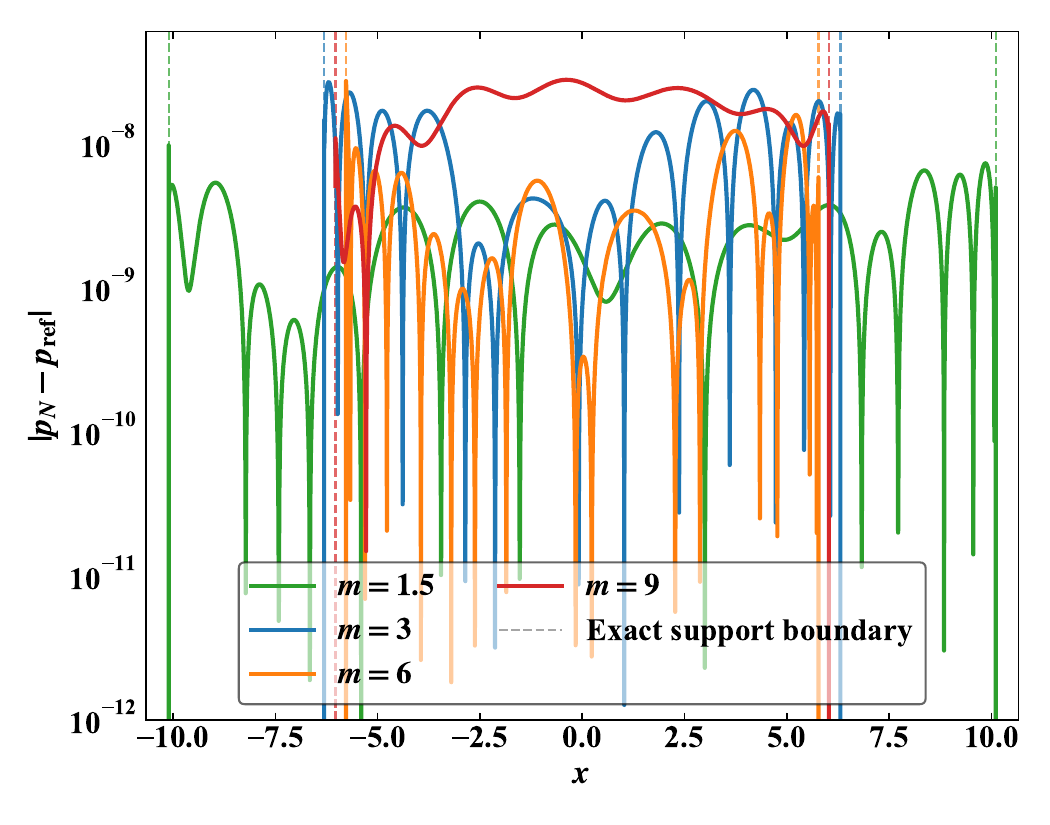}%
\includegraphics[width=.25\linewidth]{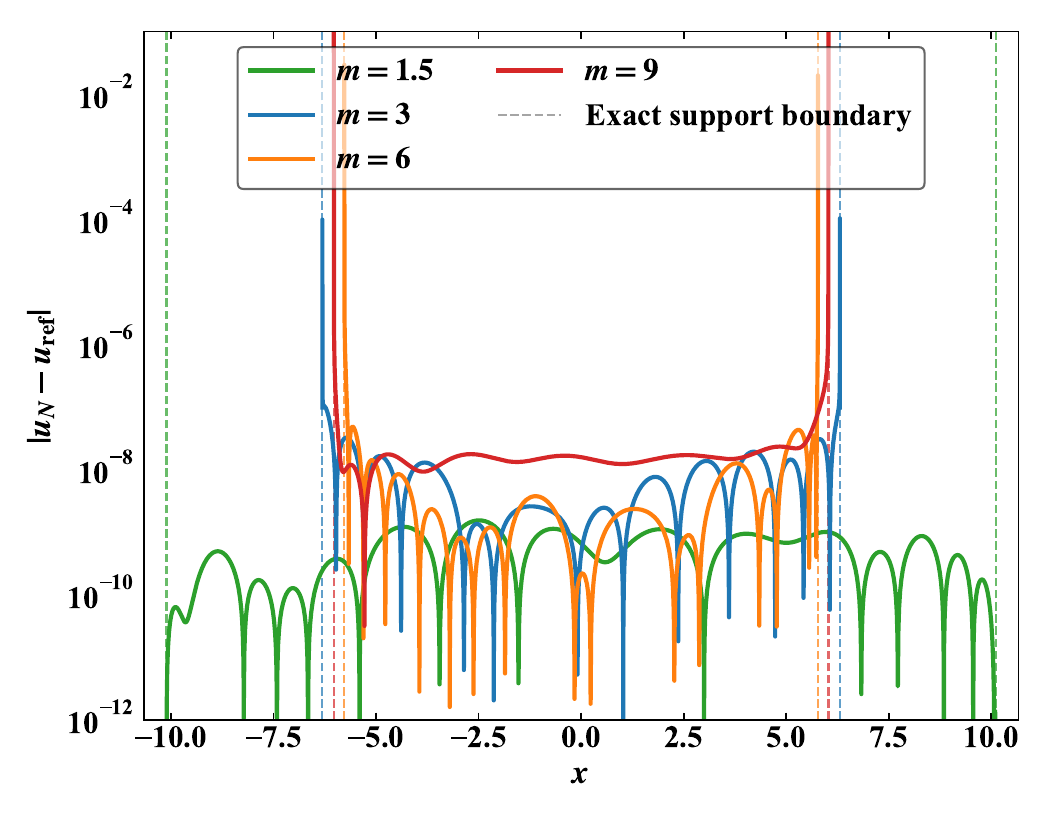}
\caption{One-dimensional Barenblatt problem. $(a,b)$ Right free-boundary
trajectories and absolute error on $[0,10]$. $(c,d)$ Pointwise absolute
pressure and density errors at $t=10$.}
\label{fig:barenblatt_1d_boundary_field_errors}
\end{figure}

Figure~\ref{fig:barenblatt_1d_density_compare_t10} compares the
numerical and exact solutions for the density variable at $t=0,2.5,5,10$
for $m=1.5,3,6,9$ (from left to right).
The numerical solutions
capture the expanding support and decreasing peak density even
for the larger $m$, where the density has lower boundary regularity.
For $m=3,6,9$, they also reproduce the steeper drop in
density toward the free boundary $\Gamma(t)$.
Figure~\ref{fig:barenblatt_1d_boundary_field_errors}(a,b) compares the
numerical and exact right free-boundary trajectories and shows their
absolute difference over $0\leq t\leq 10$.
Panels (c,d) show the pointwise absolute pressure and density errors at
$t=10$, with dashed lines marking the exact support boundaries.
The pressure errors near the free boundary are comparable in magnitude
to those in the interior of the support.
For $m=1.5$, the density errors remain small near the boundary as well as
in the interior, without the boundary peaks seen for $m=3,6,9$.
This behavior is consistent with the vanishing density gradient
at the boundary when $1<m<2$. For $m>2$, the fractional-power
boundary behavior makes the density more sensitive to small
free-boundary displacements, and the largest density errors are
concentrated near the support boundaries.

In Table~\ref{tab:pme_errors_t3}, both representations use 500 pressure
basis functions and 100 per free boundary. At $T=3$ the mass-preserving
representation gives smaller pressure, density, and free-boundary
errors for all four exponents.

\begin{table}[htb!]
\centering
\caption{Relative pressure, density, and free-boundary errors for Barenblatt
flow ($d=1$, $T=3$).}
\label{tab:pme_errors_t3}
\footnotesize
\setlength{\tabcolsep}{2.25pt}
\begin{tabular}{c ccc ccc}
\toprule
& \multicolumn{3}{c}{Standard} & \multicolumn{3}{c}{Mass-preserving} \\
\cmidrule(lr){2-4}\cmidrule(lr){5-7}
$m$ & $E_{2,\mathrm{rel}}^p(3)$ & $E_{2,\mathrm{rel}}^u(3)$ & $E_{\infty,\mathrm{rel}}^\Gamma(3)$ & $E_{2,\mathrm{rel}}^p(3)$ & $E_{2,\mathrm{rel}}^u(3)$ & $E_{\infty,\mathrm{rel}}^\Gamma(3)$ \\
\midrule
1.5 & $6.5972\times10^{-9}$ & $1.1918\times10^{-8}$ & $4.1192\times10^{-9}$ & $2.3301\times10^{-10}$ & $3.8845\times10^{-10}$ & $3.5895\times10^{-10}$ \\
3 & $1.0091\times10^{-8}$ & $1.9036\times10^{-8}$ & $3.6239\times10^{-9}$ & $2.7909\times10^{-9}$ & $8.5389\times10^{-9}$ & $3.8630\times10^{-10}$ \\
6 & $1.2274\times10^{-8}$ & $1.4169\times10^{-6}$ & $2.3135\times10^{-9}$ & $1.3938\times10^{-9}$ & $3.0676\times10^{-7}$ & $5.9276\times10^{-10}$ \\
9 & $1.5783\times10^{-8}$ & $5.3527\times10^{-6}$ & $2.0698\times10^{-9}$ & $8.6276\times10^{-9}$ & $3.9338\times10^{-6}$ & $1.8005\times10^{-9}$ \\
\bottomrule
\end{tabular}
\end{table}

Table~\ref{tab:barenblatt_split_mass} reports time-averaged mass errors
on $[0,3]$ using 17 equally spaced times. We use the same standard solutions
and separate mass-preserving runs with 500 pressure basis functions and 100 per free boundary.
With 64 normalization nodes, the discrete mass errors are below
$8\times10^{-16}$. Independent quadrature gives errors below
$1.6\times10^{-13}$ for these mass-preserving solutions.

\begin{table}[htb!]
\centering
\caption{Time-averaged relative mass errors for the one-dimensional
Barenblatt solution on $[0,3]$.}
\label{tab:barenblatt_split_mass}
\vspace{3pt}
\small
\begin{tabular}{c c cc}
\toprule
 & Standard & \multicolumn{2}{c}{Mass-preserving} \\
\cmidrule(lr){2-2}\cmidrule(lr){3-4}
$m$ & $E_{2,\mathrm{rel}}^{M,Q'}$ & $E_{2,\mathrm{rel}}^{M,Q'}$ & $E_{2,\mathrm{rel}}^{M,Q}$ \\
\midrule
1.5 & $5.8319\times10^{-9}$ & $4.78\times10^{-15}$ & $7.70\times10^{-16}$ \\
3   & $1.9917\times10^{-9}$ & $3.12\times10^{-15}$ & $4.12\times10^{-16}$ \\
6   & $1.1140\times10^{-9}$ & $4.17\times10^{-14}$ & $2.40\times10^{-16}$ \\
9   & $2.1170\times10^{-9}$ & $1.55\times10^{-13}$ & $1.67\times10^{-16}$ \\
\bottomrule
\end{tabular}
\end{table}

\medskip
We compare four configurations for $m=3$ and $T=3$ to examine the roles
of the field variable and the treatment of the free boundary.
The $u_{\mathrm{fix}}$ model represents the density on the fixed
background domain $\mathcal D$ and forms its least-squares loss from
the PDE, initial, and boundary residuals of \eqref{eq:density_problem}.
For $p_{\mathrm{fix}}$, we use $p=P(u)$ and evaluate the pressure
residual from \eqref{eq:pressure_pde_general} throughout the same
fixed domain. The loss also includes the residuals for the initial
pressure $P(u_0)$ and for $p=0$ on $\partial\mathcal D$.
The $u_{\mathrm{free}}$ model parameterizes the density $u$ and the
free boundary $\Gamma$ separately. Its loss uses the density
equation in the evolving interval, the initial data, zero density at both
free boundaries, and Darcy's law with $-m u^{m-2}u_x$ evaluated just inside
each free boundary. The proposed method combines separate pressure and
free boundary representations with the mass normalization in
\eqref{eq:mass_preserving_pressure_representation}.
The three comparison models use their original training settings,
with mass normalization used only in the proposed method.

Table~\ref{tab:barenblatt_1d_ablation_m3_t3} reports the density errors
$E_{2,\mathrm{rel}}^u(3)$ and $E_{\infty,\mathrm{abs}}^u(3)$ from
\eqref{eq:numerical_error_definitions}, evaluated over $\mathcal D$.
The proposed method gives the smallest errors in both metrics.
For this $m=3$ Barenblatt solution, the zero-extended pressure has a
jump in its first derivative at the free boundary, and the density
behaves as $u\sim c(t)\delta^{1/2}$ with $\delta$ the distance to
the free boundary from within the support and $c(t)>0$.
The fixed-domain representations must resolve these losses of
regularity within $\mathcal D$. In $u_{\mathrm{free}}$, the
unbounded density gradient at the free boundary makes approximation
and derivative-based residual fitting difficult with smooth basis
functions. The proposed method approximates the pressure within the
evolving support, where it is smooth up to the free boundary from
the interior and has a finite one-sided derivative.

\begin{table}[htb!]
\centering
\caption{Density errors at $T=3$ for four configurations of the
one-dimensional Barenblatt problem with $m=3$.}
\label{tab:barenblatt_1d_ablation_m3_t3}
\small
\begin{tabular}{lcc}
\toprule
Method & $E_{2,\mathrm{rel}}^u(T)$ & $E_{\infty,\mathrm{abs}}^u(T)$ \\
\midrule
$u_{\mathrm{fix}}$ & $4.3331\times10^{-2}$ & $1.4678\times10^{-1}$ \\
$p_{\mathrm{fix}}$ & $1.0926\times10^{-1}$ & $2.4667\times10^{-1}$ \\
$u_{\mathrm{free}}$ & $8.5494\times10^{-1}$ & $6.6969\times10^{-1}$ \\
Proposed method & $8.5389\times10^{-9}$ & $4.9068\times10^{-5}$ \\
\bottomrule
\end{tabular}
\end{table}

\medskip
For $m=8$ and $C=1$, we compare with the high-order finite-volume
WENO schemes~\cite{arbogast2019finite}. The solution
evolves from analytic time $1$ to $1.05$, so the elapsed time is $T=0.05$.
Following their evaluation, we compute density errors in the smooth interior
region $[-1.5,1.5]$ on a uniform mesh of $M=160$ cells over $[-6,6]$.
Table~\ref{tab:barenblatt_1d_weno_comparison} compares the published
errors with those of the proposed method. We evaluate our errors using
cell averages on the same mesh, with weight $\omega_i=h=12/160$ in
the $L^1$ norm.
Both the WENO schemes and the proposed method give small density errors
in the smooth interior region $[-1.5,1.5]$.

\begin{table}[htb!]
\centering
\caption{Absolute density errors in $[-1.5,1.5]$ for the
one-dimensional Barenblatt problem with $m=8$ at $T=0.05$.
Arbogast et al.~\cite{arbogast2019finite} report the WENO results for $M=160$.}
\label{tab:barenblatt_1d_weno_comparison}
\small
\begin{tabular}{lcc}
\toprule
Method & $E_{1,\mathrm{abs}}^u(T)$ & $E_{\infty,\mathrm{abs}}^u(T)$ \\
\midrule
SSP2/WENO5/WENO-AO(4,3) & $1.815\times10^{-9}$ & $1.427\times10^{-9}$ \\
SSP3/WENO7/WENO-AO(6,4) & $1.822\times10^{-10}$ & $3.859\times10^{-10}$ \\
Proposed method & $1.0005\times10^{-12}$ & $3.3877\times10^{-13}$ \\
\bottomrule
\end{tabular}
\end{table}

For $m=2.5$ and $C=1$, the flow dynamic scheme and the proposed method
both start from the Barenblatt solution at analytic time~$1$.
Table~\ref{tab:barenblatt_1d_cheng_comparison} compares their $L^2$
density errors on their respective numerical supports at elapsed time $T=0.5$.

\begin{table}[htb!]
\centering
\caption{Absolute $L^2$ density errors for the one-dimensional
Barenblatt problem. We evaluate our error at the midpoints of 800
cells in the numerical support, weighting each squared error by the
physical cell width.}
\label{tab:barenblatt_1d_cheng_comparison}
\small
\begin{tabular}{lc}
\toprule
Method & $E_{2,\mathrm{abs}}^u(T)$ \\
\midrule
Flow dynamic scheme~\cite{cheng2025flow} ($M=800$) & $8.7376\times10^{-5}$ \\
Proposed method & $3.0032\times10^{-11}$ \\
\bottomrule
\end{tabular}
\end{table}

For $m=3$ and $C=1$, we compare with the two energetic variational
schemes in~\cite{duan2019numerical}. The computation starts from the
exact Barenblatt solution at analytic time~$1$, so the elapsed time
$T=1$ corresponds to analytic time~$2$.
Table~\ref{tab:barenblatt_1d_duan_comparison} compares the published
density errors for $M=8000$ with our error, evaluated in the same
discrete $L^2$ norm on $8000$ intervals of the numerical support.

\begin{table}[htb!]
\centering
\caption{Absolute $L^2$ density errors for the one-dimensional
Barenblatt problem with $m=3$ at $T=1$.}
\label{tab:barenblatt_1d_duan_comparison}
\small
\begin{tabular}{lc}
\toprule
Method & $E_{2,\mathrm{abs}}^u(T)$ \\
\midrule
Case~1 \cite{duan2019numerical} & $1.7310\times10^{-4}$ \\
Case~2 \cite{duan2019numerical} & $6.0168\times10^{-4}$ \\
Proposed method & $1.2880\times10^{-7}$ \\
\bottomrule
\end{tabular}
\end{table}

\medskip
\noindent\textbf{Case 2. Two-dimensional case.}
We take $d=2$, $C=(m-1)/m$, and $m\in\{1.5,3,6,9\}$,
with final time $T=3$. We assess the pressure, density, free-boundary,
and mass errors of the mass-preserving representation on $[0,3]$.
In two and three dimensions, we represent the radius about the fixed
origin by
\begin{equation*}
R_N(\boldsymbol z,t)=\sum_{j=1}^{N_R}\beta_j^\Gamma
\sin\!\left(\boldsymbol w_j^\Gamma\cdot\boldsymbol z
+w_{j,t}^\Gamma t+b_j^\Gamma\right).
\end{equation*}
In polar coordinates, we take $\boldsymbol z=\xi$, $0\leq\xi<2\pi$,
and write the free boundary as
$\boldsymbol X_N(\xi,t)=R_N(\xi,t)(\cos\xi,\sin\xi)$.
In both cases, the computational domain is given along each ray by
$0\leq r<R_N(\boldsymbol z,t)$.
With the hidden weights and biases fixed, we solve jointly for the
radius and pressure coefficients. The mass-preserving representation
of the pressure is given by \eqref{eq:mass_preserving_pressure_representation}.

Table~\ref{tab:pme_2d_errors_t3} compares the relative $L^2$ pressure
and density errors and the relative maximum free-boundary errors
of the standard and mass-preserving representations at $T=3$.
The mass-preserving results have smaller pressure, density, and
free-boundary errors for all four tested exponents.
With 128 radial and 64 angular nodes for normalization, the mass-preserving
solutions give time-averaged relative mass errors below $3\times10^{-16}$
on $[0,3]$. Independent quadrature gives errors below $2.3\times10^{-13}$.

\begin{table}[htb!]
\centering
\caption{Relative pressure and density errors $E_{2,\mathrm{rel}}^p$
and $E_{2,\mathrm{rel}}^u$, and boundary errors
$E_{\infty,\mathrm{rel}}^\Gamma(T)$ in two dimensions with final
time $T=3$. Boundary errors are normalized by $L_*=2R(0)$,
as defined in \eqref{eq:free_boundary_fixed_time_errors}.}
\label{tab:pme_2d_errors_t3}
\footnotesize
\setlength{\tabcolsep}{2.25pt}
\begin{tabular}{c ccc ccc}
\toprule
& \multicolumn{3}{c}{Standard} & \multicolumn{3}{c}{Mass-preserving} \\
\cmidrule(lr){2-4}\cmidrule(lr){5-7}
$m$ & $E_{2,\mathrm{rel}}^p(3)$ & $E_{2,\mathrm{rel}}^u(3)$ & $E_{\infty,\mathrm{rel}}^\Gamma(3)$ & $E_{2,\mathrm{rel}}^p(3)$ & $E_{2,\mathrm{rel}}^u(3)$ & $E_{\infty,\mathrm{rel}}^\Gamma(3)$ \\
\midrule
1.5 & $1.8468\times10^{-9}$ & $2.0103\times10^{-9}$ & $7.8289\times10^{-8}$ & $2.5360\times10^{-10}$ & $2.5613\times10^{-10}$ & $1.9331\times10^{-10}$ \\
3 & $4.2543\times10^{-9}$ & $1.0377\times10^{-8}$ & $9.3269\times10^{-9}$ & $4.2154\times10^{-10}$ & $1.3359\times10^{-9}$ & $1.7816\times10^{-9}$ \\
6 & $1.0205\times10^{-8}$ & $2.5735\times10^{-6}$ & $6.2978\times10^{-8}$ & $2.1874\times10^{-9}$ & $6.2798\times10^{-7}$ & $2.9934\times10^{-9}$ \\
9 & $2.2309\times10^{-8}$ & $2.1140\times10^{-5}$ & $4.2902\times10^{-7}$ & $7.9986\times10^{-9}$ & $4.1860\times10^{-6}$ & $3.3715\times10^{-8}$ \\
\bottomrule
\end{tabular}
\end{table}

\begin{figure}[htb!]
\begin{center}
\mbox{%
\makebox[0.245\textwidth][c]{$m=1.5$}%
\makebox[0.245\textwidth][c]{$m=3$}%
\makebox[0.245\textwidth][c]{$m=6$}%
\makebox[0.245\textwidth][c]{$m=9$}%
}
\\[0.3em]
\mbox{%
\includegraphics[width=0.245\textwidth]{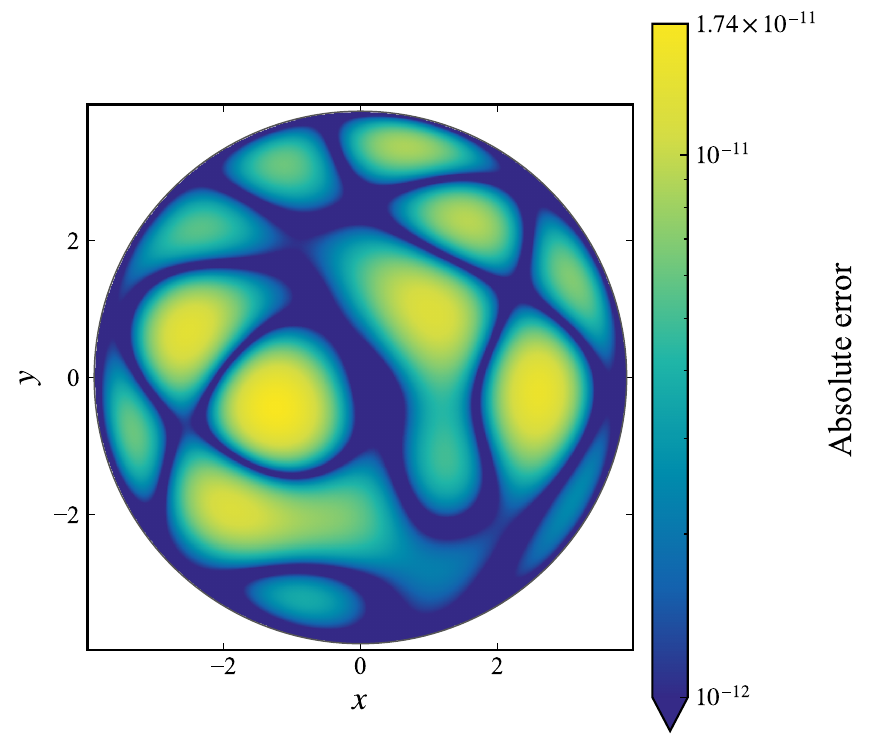}%
\includegraphics[width=0.245\textwidth]{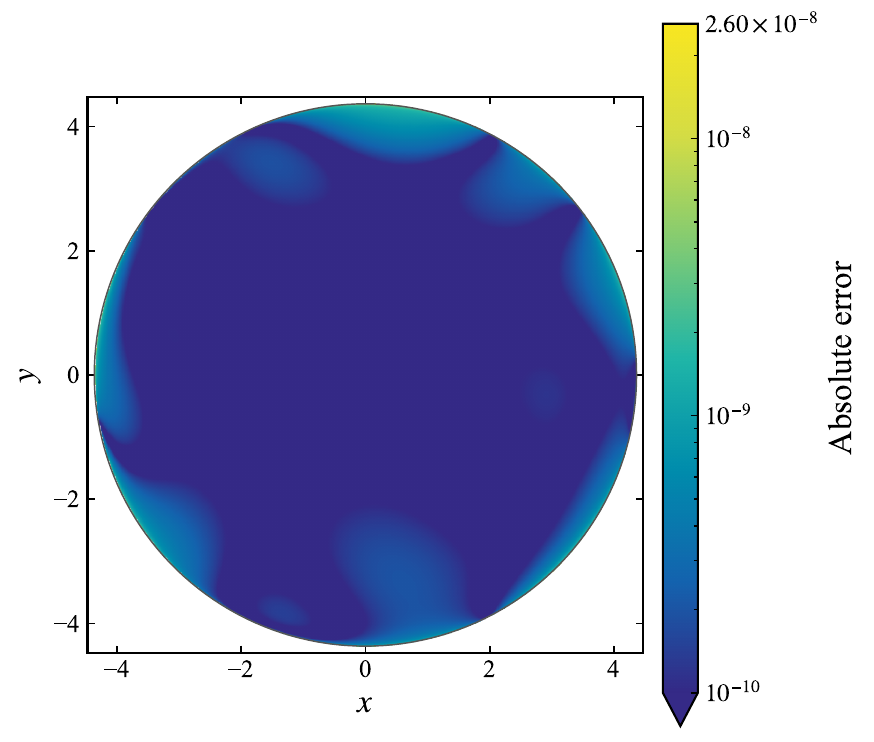}%
\includegraphics[width=0.245\textwidth]{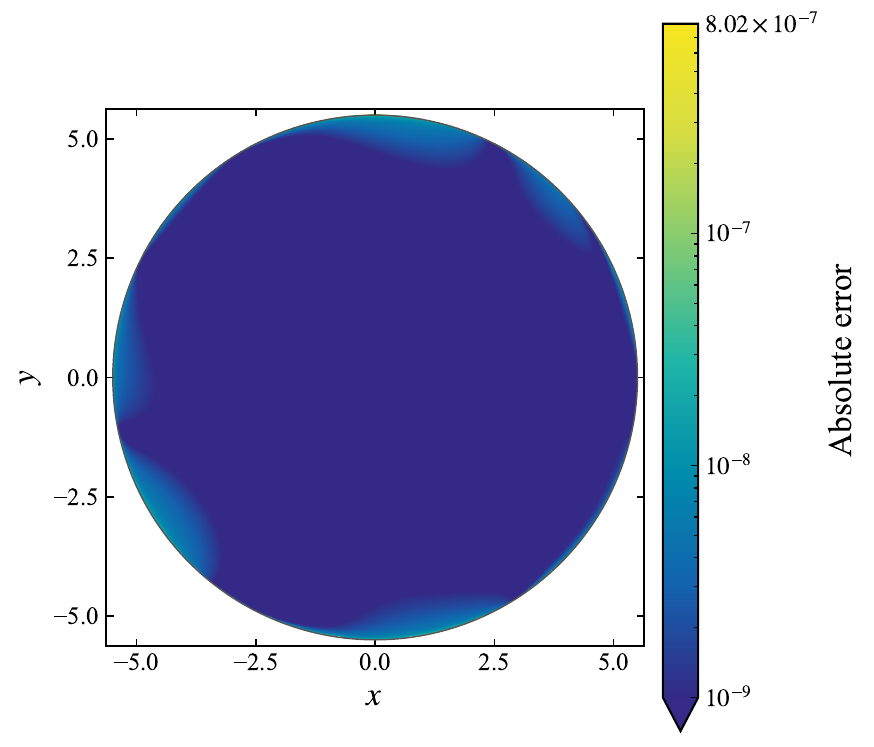}%
\includegraphics[width=0.245\textwidth]{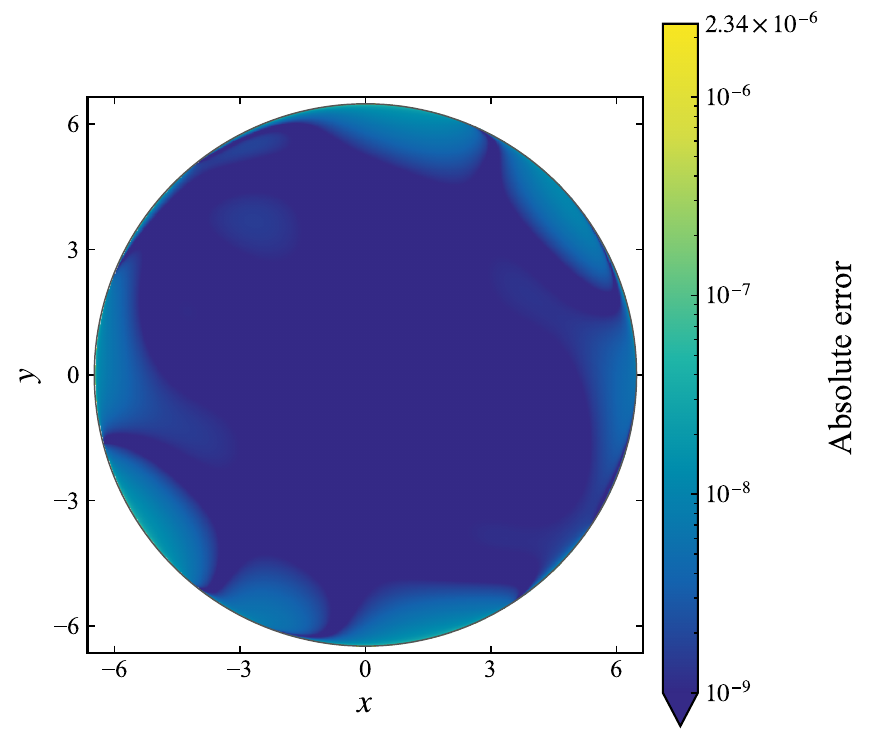}%
}
\end{center}
\vskip-10pt
\caption{Pointwise density error at
$t=3$ for the two-dimensional Barenblatt problem.}
\label{fig:barenblatt_2d_abs_error_distribution}
\end{figure}

Figure~\ref{fig:barenblatt_2d_abs_error_distribution} shows the absolute
density errors at $t=3$ for $m=1.5,3,6,9$ (left to right). For $m=1.5$,
the errors are relatively evenly distributed over the support,
with a maximum of order $10^{-11}$. For $m=3,6,9$, the largest
errors occur near the free boundary, while the interior errors
are smaller.

\begin{figure}[htb!]
\begin{center}
\mbox{%
\makebox[0.245\textwidth][c]{$m=1.5$}%
\makebox[0.245\textwidth][c]{$m=3$}%
\makebox[0.245\textwidth][c]{$m=6$}%
\makebox[0.245\textwidth][c]{$m=9$}%
}
\\[0.3em]
\mbox{%
\includegraphics[width=0.245\textwidth]{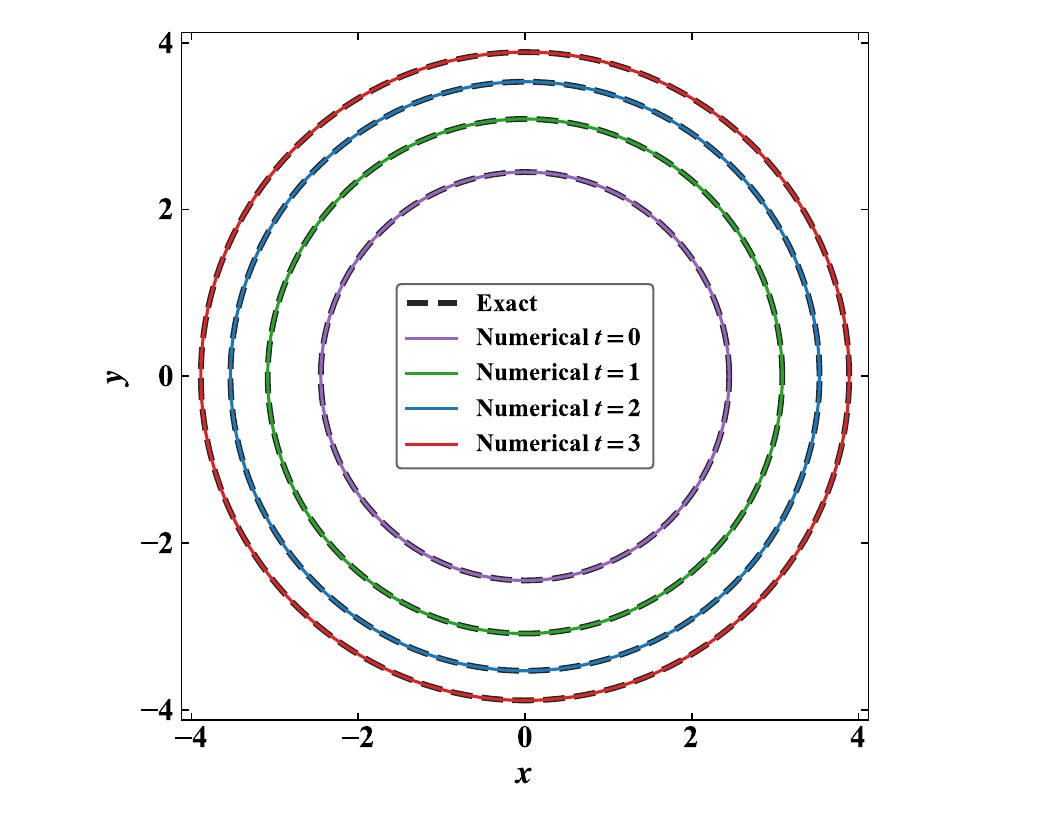}%
\includegraphics[width=0.245\textwidth]{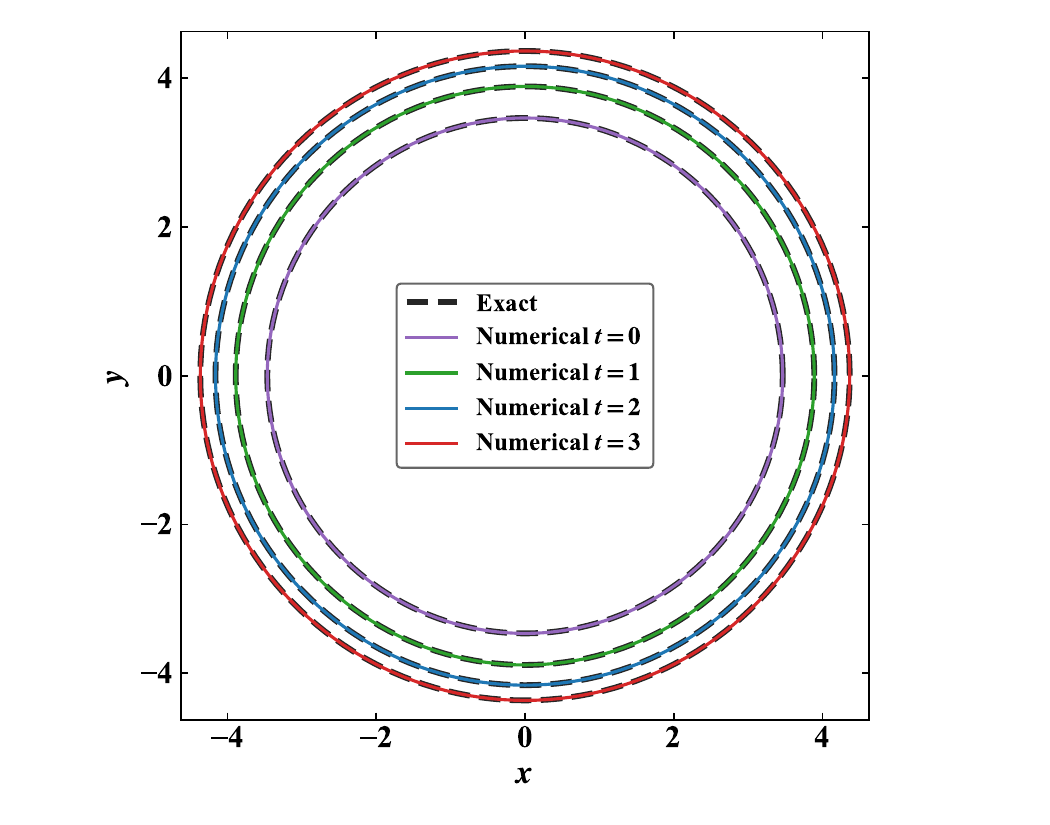}%
\includegraphics[width=0.245\textwidth]{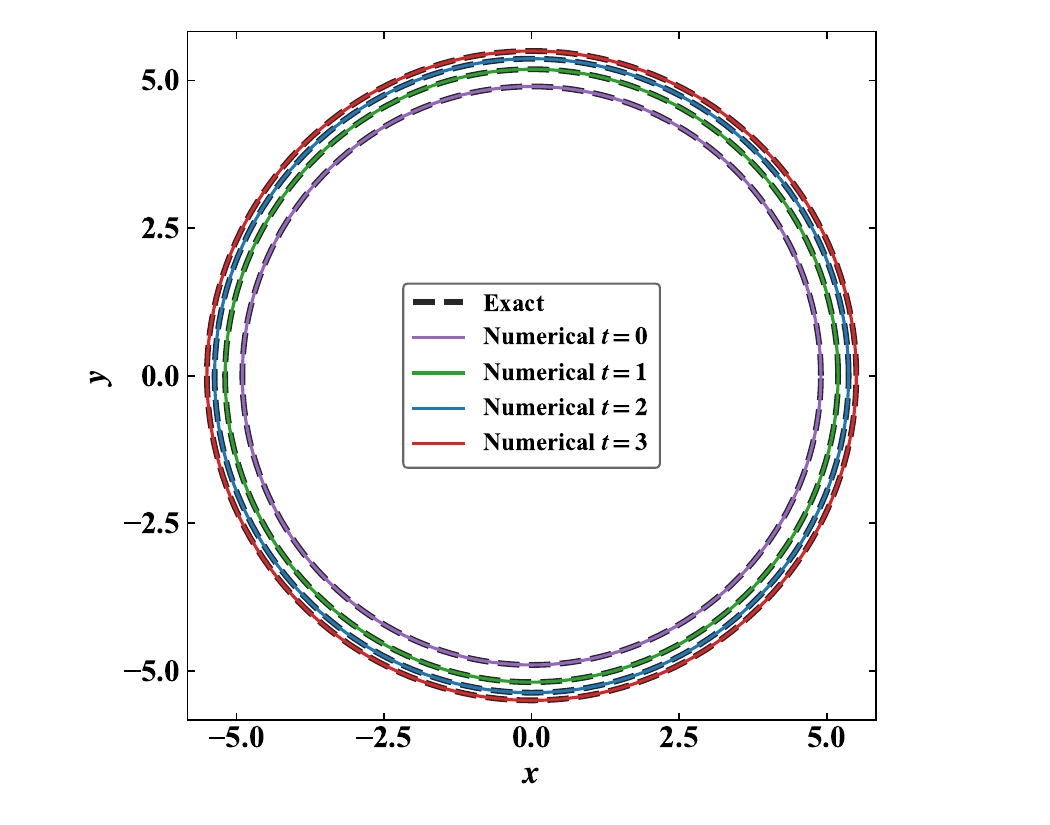}%
\includegraphics[width=0.245\textwidth]{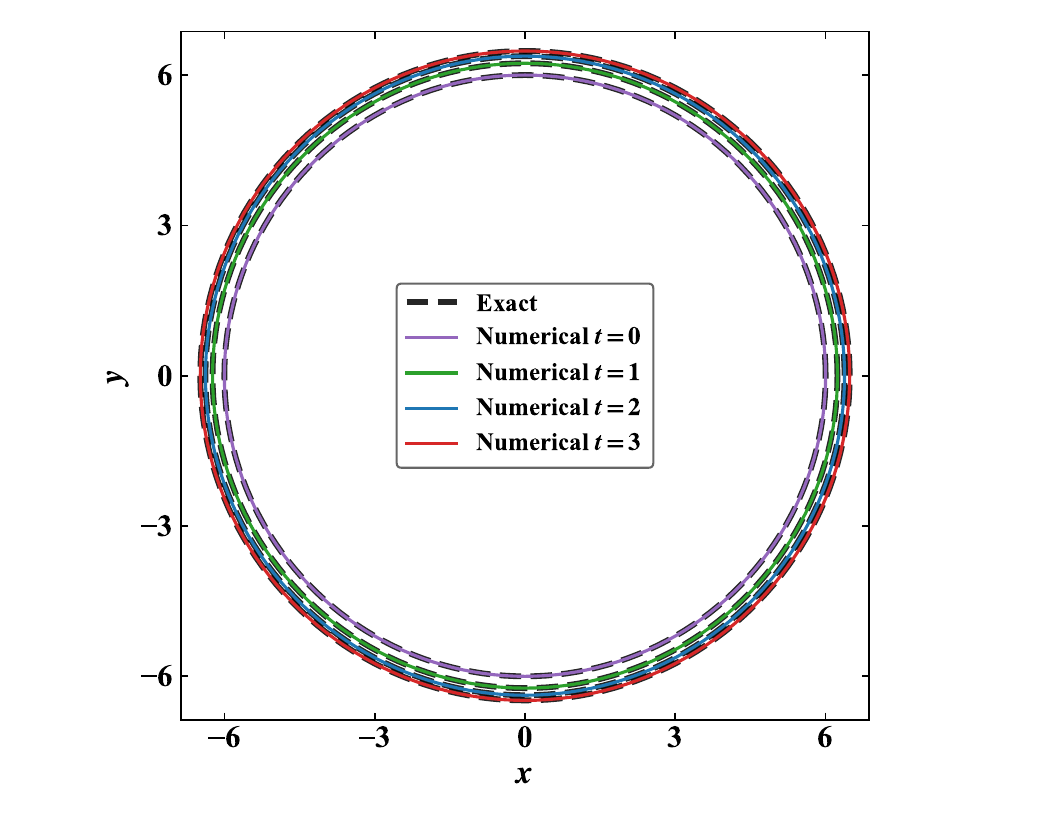}%
}
\end{center}
\vskip-10pt
\caption{Free-boundary comparisons of numerical and exact for the two-dimensional Barenblatt problem.}
\label{fig:barenblatt_2d_support_boundary}
\end{figure}

\begin{figure}[htbp]
\centering
{\small\makebox[.33\linewidth]{$d=2$}\hspace{1em}%
\makebox[.33\linewidth]{$d=3$}}\\[2pt]
\includegraphics[width=.33\linewidth]{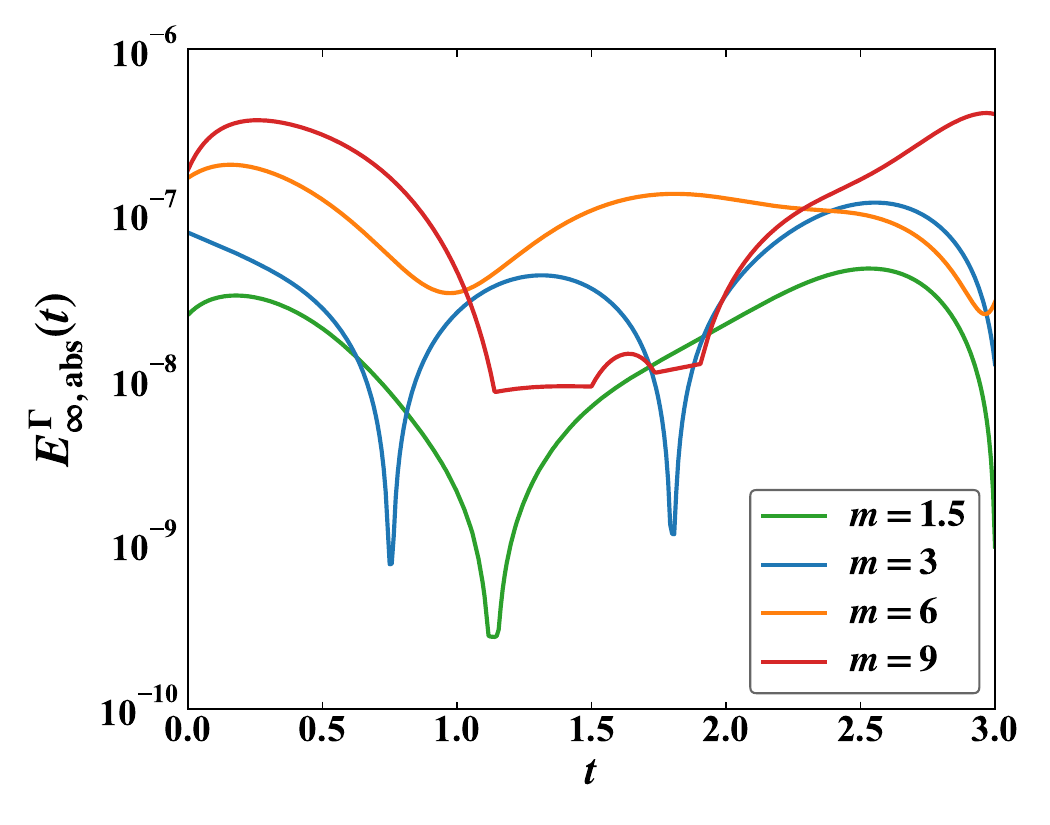}\hspace{1em}%
\includegraphics[width=.33\linewidth]{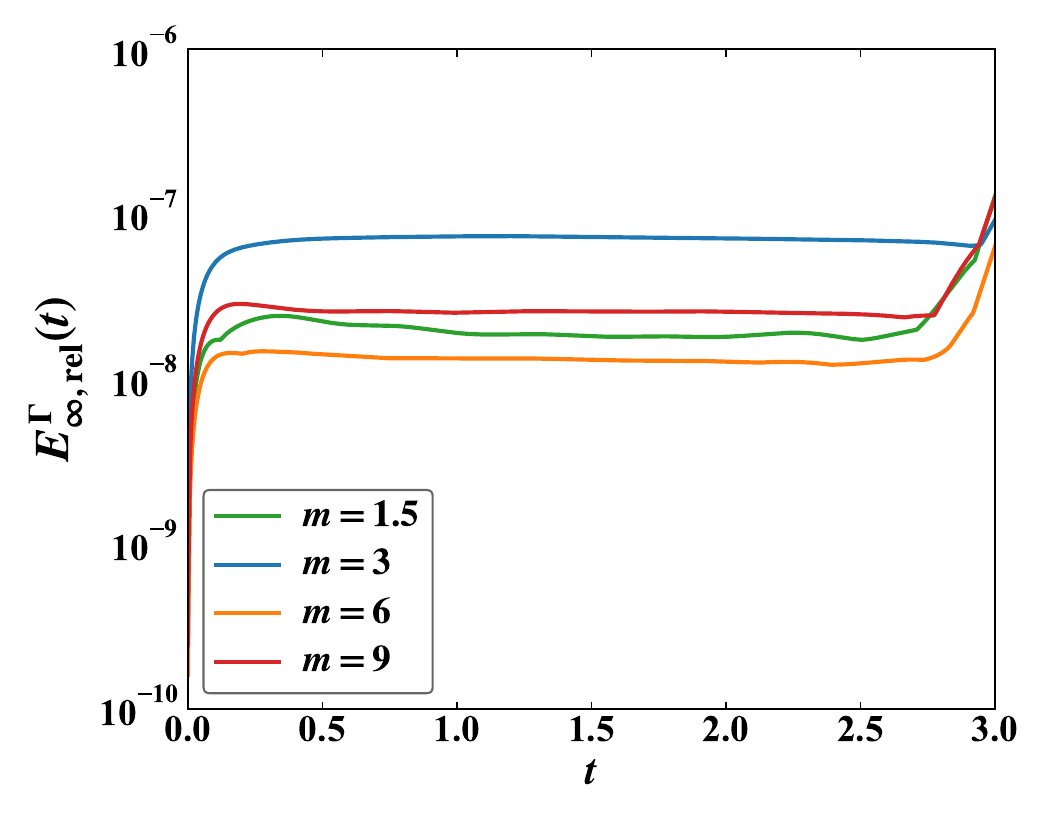}
\caption{Barenblatt free-boundary errors. The panels show the absolute error
$E_{\infty,\mathrm{abs}}^\Gamma(t)$ for $d=2$ (left) and the relative error
$E_{\infty,\mathrm{rel}}^\Gamma(t)$ for $d=3$ (right).}
\label{fig:barenblatt_boundary_errors_2d_3d}
\end{figure}

Figure~\ref{fig:barenblatt_2d_support_boundary} compares the numerical
and exact free boundaries at $t=0,1,2,3$ for $m=1.5,3,6,9$
from left to right. The numerical and exact free boundaries are in close
agreement at the reported times for all tested values of $m$.
The support boundary moves outward more slowly for larger $m$.
The left panel of Figure~\ref{fig:barenblatt_boundary_errors_2d_3d} shows the
absolute boundary errors for all four exponents over $t\in[0,3]$.

\medskip
\noindent\textbf{Case 3. Three-dimensional case.}
We take $d=3$, $C=(m-1)/m$, and $m\in\{1.5,3,6,9\}$,
with final time $T=3$. This case examines the approximation accuracy
and discrete mass preservation in three dimensions across the same
range of density regularity as in the one-dimensional case.
In spherical coordinates, let
$\boldsymbol\omega=(\sin\eta\cos\xi,\sin\eta\sin\xi,\cos\eta)$,
where $0\leq\xi<2\pi$ and $0\leq\eta\leq\pi$.
Taking $\boldsymbol z=\boldsymbol\omega$ gives the free boundary
$\boldsymbol X_N(\xi,\eta,t)=R_N(\boldsymbol\omega,t)\boldsymbol\omega$.
As in two dimensions, we solve jointly for
the radius and pressure coefficients.

\begin{figure}[htb!]
\begin{center}
\mbox{%
\makebox[0.245\textwidth][c]{$m=1.5$}%
\makebox[0.245\textwidth][c]{$m=3$}%
\makebox[0.245\textwidth][c]{$m=6$}%
\makebox[0.245\textwidth][c]{$m=9$}%
}
\\[0.3em]
\mbox{%
\includegraphics[width=0.245\textwidth]{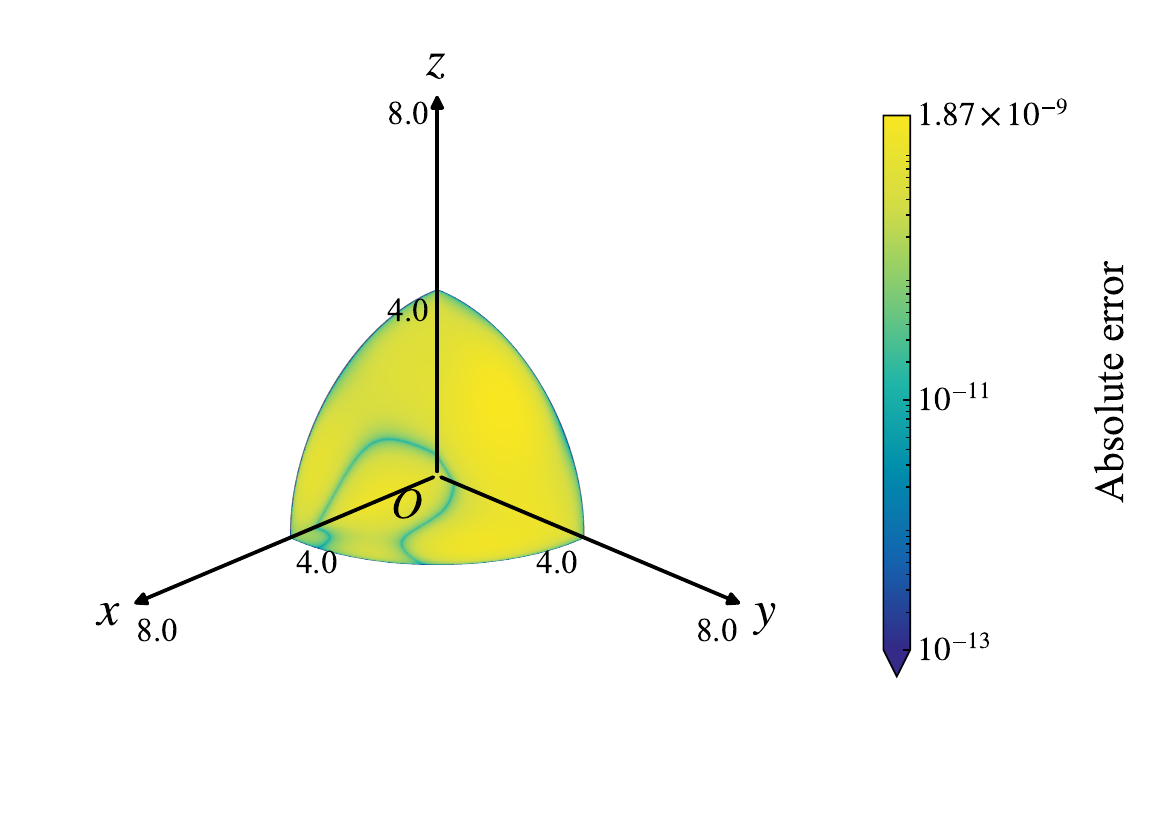}%
\includegraphics[width=0.245\textwidth]{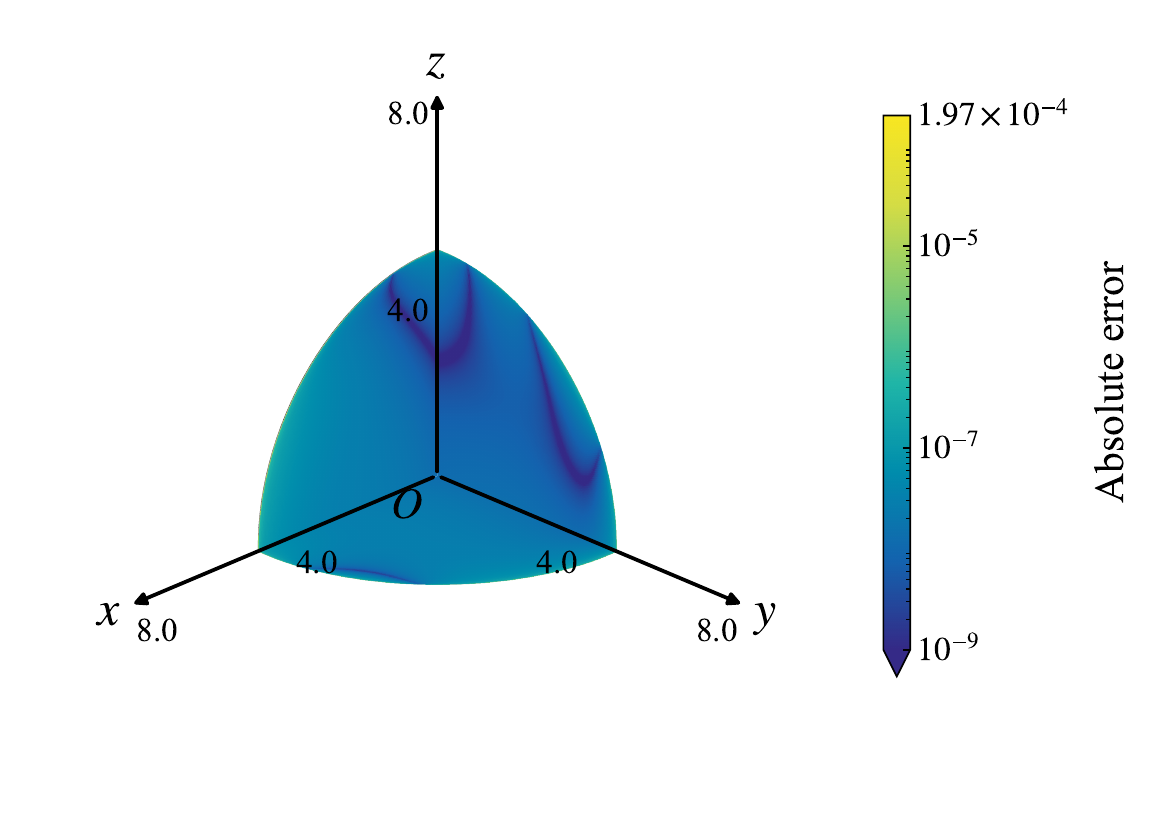}%
\includegraphics[width=0.245\textwidth]{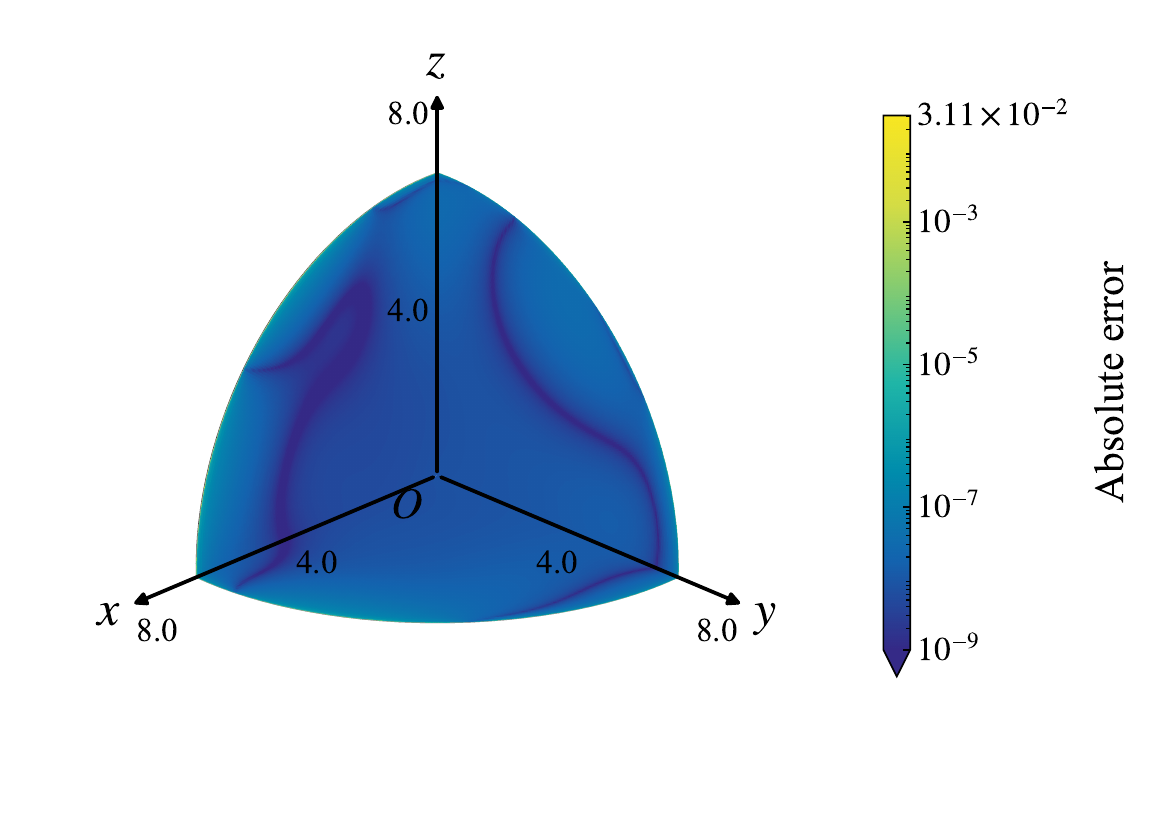}%
\includegraphics[width=0.245\textwidth]{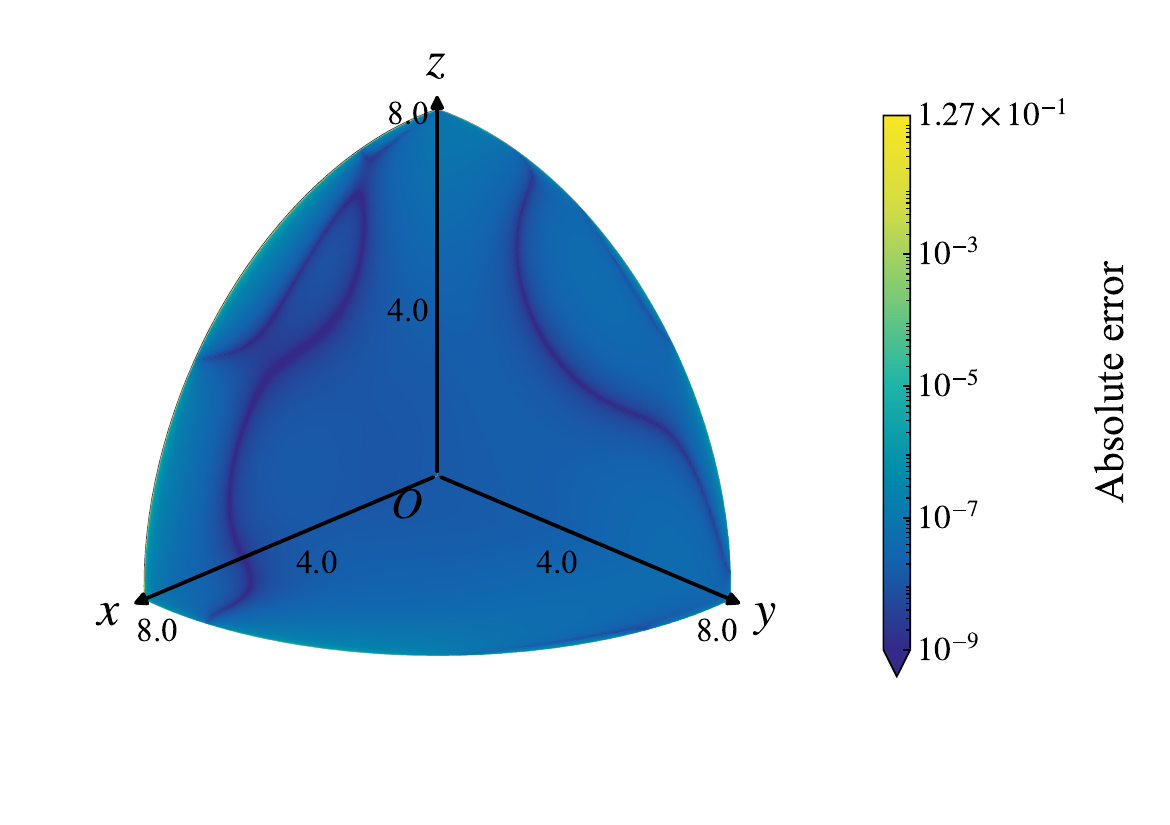}%
}
\end{center}
\vskip-10pt
\caption{Pointwise density error $\lvert u_N-u_{\mathrm{ref}}\rvert$ on
three coordinate sections at $t=3$ for the three-dimensional Barenblatt problem.}
\label{fig:barenblatt_3d_abs_error_distribution}
\end{figure}

\begin{samepage}
Table~\ref{tab:pme_3d_errors_t3} reports the pressure, density, and
free-boundary errors at $T=3$ and the time-averaged relative discrete
mass errors on $[0,3]$ for the mass-preserving representation.
\end{samepage}
Figure~\ref{fig:barenblatt_3d_abs_error_distribution} shows the
absolute density errors on three coordinate sections at $T=3$
for $m=1.5,3,6,9$ (left to right). For $m=1.5$, the errors remain small throughout
the displayed sections, with a maximum of order $10^{-9}$.
For $m=3,6,9$, the largest errors are concentrated near the free
boundary, while the interior errors are smaller.

The right panel of Figure~\ref{fig:barenblatt_boundary_errors_2d_3d} presents the
relative free-boundary errors $E_{\infty,\mathrm{rel}}^\Gamma(t)$
over $t\in[0,3]$ for $m=1.5,3,6,9$.
The errors remain below $1.3\times10^{-7}$ throughout this interval
and increase near the final time.

\begin{table}[!b]
\centering
\caption{Relative pressure, density, and free-boundary errors at $T=3$ and
time-averaged relative mass errors on $[0,3]$ for the three-dimensional
mass-preserving Barenblatt solutions. The last two columns use the
normalization quadrature $Q$ and the independent quadrature $Q'$.
The $Q'$ estimates for $m=6,9$ remain sensitive to spatial refinement.}
\label{tab:pme_3d_errors_t3}
\small
\setlength{\tabcolsep}{3pt}
\begin{tabular}{c ccc cc}
\toprule
$m$ & $E_{2,\mathrm{rel}}^p(3)$ & $E_{2,\mathrm{rel}}^u(3)$ & $E_{\infty,\mathrm{rel}}^\Gamma(3)$ & $E_{2,\mathrm{rel}}^{M,Q}([0,3])$ & $E_{2,\mathrm{rel}}^{M,Q'}([0,3])$ \\
\midrule
1.5 & $7.6327\times10^{-8}$ & $6.9200\times10^{-8}$ & $1.2869\times10^{-7}$ & $5.3680\times10^{-16}$ & $1.0176\times10^{-13}$ \\
3   & $1.4658\times10^{-7}$ & $3.5384\times10^{-7}$ & $9.2365\times10^{-8}$ & $4.4240\times10^{-16}$ & $2.4160\times10^{-11}$ \\
6   & $8.0133\times10^{-8}$ & $9.9085\times10^{-6}$ & $6.3703\times10^{-8}$ & $4.3800\times10^{-16}$ & $1.4363\times10^{-10}$ \\
9   & $2.1035\times10^{-7}$ & $4.5619\times10^{-5}$ & $1.2452\times10^{-7}$ & $3.6610\times10^{-16}$ & $4.1246\times10^{-10}$ \\
\bottomrule
\end{tabular}
\end{table}

\subsection{Two-dimensional horseshoe-shaped support}
\label{sec:horseshoe_support}

We next consider a two-dimensional PME with a horseshoe-shaped initial
support, following
Xiao and Xu~\cite{xiao2025moving}.
A related example with complex support geometry is presented
in~\cite{vijaywargiya2024two}.
This example examines the evolution of the density and
free boundary from a nonconvex initial positivity set.
For $m=2$, the governing equation is $u_t=\Delta(u^2)$.
We parameterize the moving free boundary by a periodic cubic spline
(see Section~SM4.1 of the supplementary material).
At $t=0$, the spline encloses the initial positivity set $\Omega(0)$.
The initial density is prescribed as
\[
u_0(\boldsymbol{x})
=
\begin{cases}
50\left[d_h(\boldsymbol{x})
\left(\frac12-d_h(\boldsymbol{x})\right)\right]^2,
& \boldsymbol{x}\in\Omega(0),\\
0, & \text{otherwise},
\end{cases}
\]
where $d_h(\boldsymbol{x})$ denotes the interior distance
to $\partial\Omega(0)$.

\begin{figure}[H]
\begin{center}
\mbox{%
\makebox[0.245\textwidth][c]{$t=0$}%
\makebox[0.245\textwidth][c]{$t=0.1$}%
\makebox[0.245\textwidth][c]{$t=0.2$}%
\makebox[0.245\textwidth][c]{$t=0.3$}%
}
\\[0.3em]
\mbox{%
\includegraphics[width=0.245\textwidth]{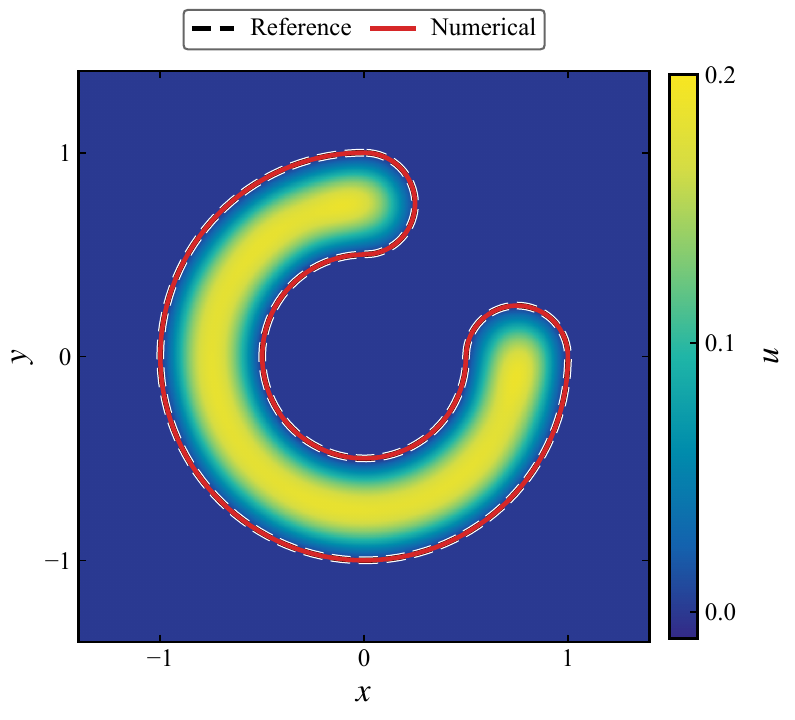}%
\includegraphics[width=0.245\textwidth]{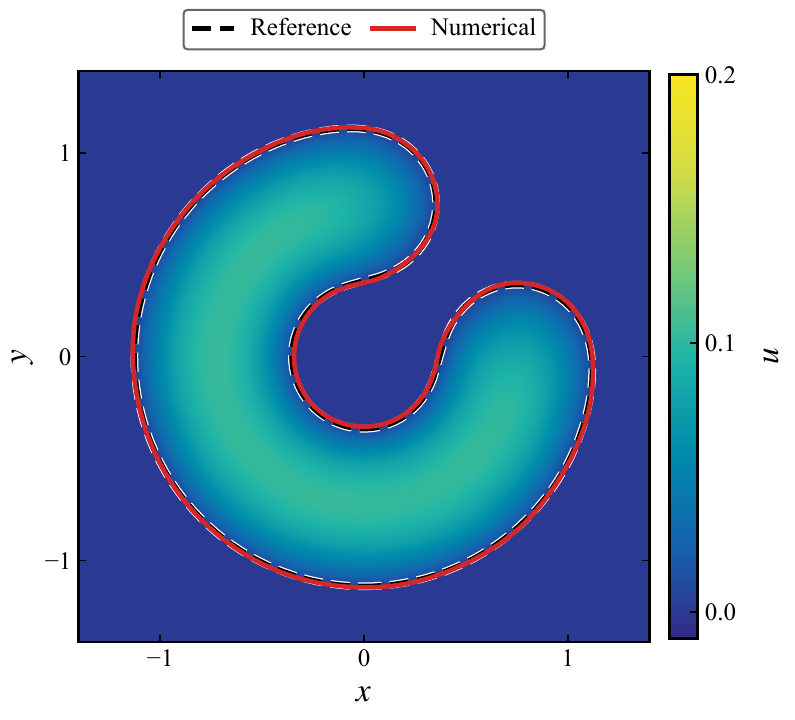}%
\includegraphics[width=0.245\textwidth]{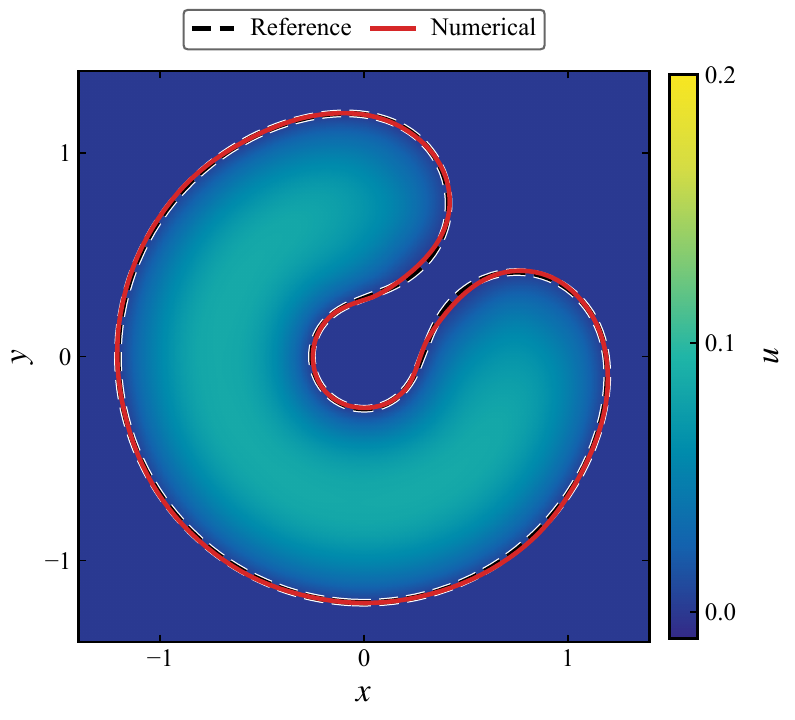}%
\includegraphics[width=0.245\textwidth]{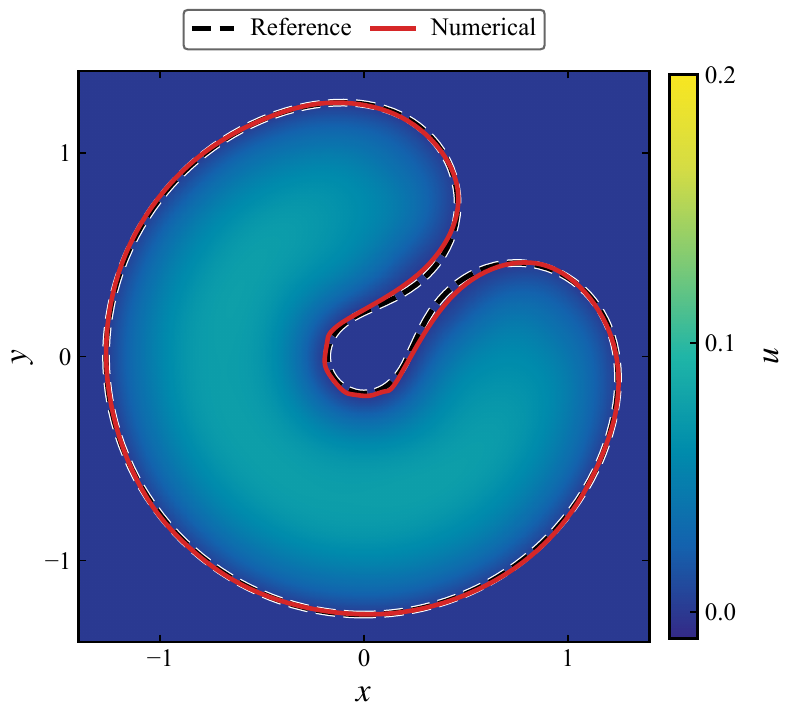}%
}
\end{center}
\vskip-10pt
\caption{Density and free-boundary evolution from a horseshoe-shaped initial support.}
\label{fig:horseshoe_density_heatmaps}
\end{figure}

Figure~\ref{fig:horseshoe_density_heatmaps} shows the outward motion
of the initially nonconvex support boundary. The dashed curve at $t=0$
is the prescribed initial spline. At later times, the dashed curves
are obtained by extrapolating the finite-volume reference pressure to zero.

\subsection{Waiting time simulation}
\label{sec:waiting time}

Waiting time may occur when the initial profile touches the vacuum region sufficiently flatly near the support boundary \cite{lacey1982waiting}. In this example, we prescribe the compactly supported initial density
\begin{equation*}
    u_0(x)
=
\left[
\frac{m-1}{4m}\sin^2 x\left(3+\sin^2 x\right)
\right]^{\frac{1}{m-1}}
\mathbf{1}_{[-\pi,0]}(x),
\qquad m>1,
\end{equation*}
so that the initial positivity set is $(-\pi,0)$.
The corresponding initial pressure satisfies
$p_0'(-\pi^+)=p_0'(0^-)=0$, so the Darcy-type interface law
$V_n=-\partial_n p$ gives zero initial normal velocity at both
free boundaries. We use this law throughout the
computation, evaluating $\partial_n p$ from the numerical pressure. We do
not define or compute a separate numerical waiting time.

\begin{figure}[htbp]
\centering
\includegraphics[width=\linewidth]{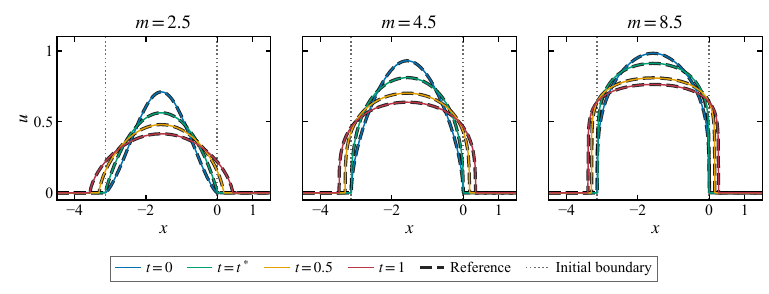}
\caption{Comparison of numerical and reference solutions for the waiting-time problem.}
\label{fig:waiting_time_density_evolution}
\end{figure}

Figure~\ref{fig:waiting_time_density_evolution} compares the numerical and
finite-volume reference solutions for $m=2.5,4.5,8.5$. At the theoretical waiting time
$t^*=2/[3(m+1)]$~\cite{aronson1983initially}, the computed free boundaries remain
close to their initial positions. At $t=0.5$ and $t=1$, both free boundaries
have moved outward and the peak density decreases for all three exponents.

\subsection{Two-box problem}
\label{sec:two_box}

We consider the one-dimensional PME $u_t=\partial_{xx}(u^5)$ with
two initially disjoint boxes. For $I_L=[-3.7,-0.7]$ and
$I_R=[0.7,3.7]$, the initial density is
\begin{equation}
\label{eq:two_box_initial}
u_0(x)=\mathbf{1}_{I_L}(x)+h\,\mathbf{1}_{I_R}(x),
\qquad h\in\{1,2\}.
\end{equation}
For $h=1$, the initial data give the equal-height two-box
problem~\cite{yan2013nonsymmetric,wang2020local}. Before contact,
we normalize the density separately on the two intervals to their
initial masses $3$ and $3h$. After contact, we use the total mass
$M_0=3(1+h)$ on the merged interval.

\begin{figure}[htb!]
\centering
\makebox[\linewidth][c]{%
  \vbox to .43032\linewidth{%
    \offinterlineskip\vfil
    \hbox{\small%
      \makebox[.245\linewidth][c]{$t=0$}%
      \makebox[.245\linewidth][c]{$t=0.6$}%
      \makebox[.245\linewidth][c]{$t=T_N^*$}%
      \makebox[.245\linewidth][c]{$t=2$}}%
    \hbox{%
      \includegraphics[width=.245\linewidth]{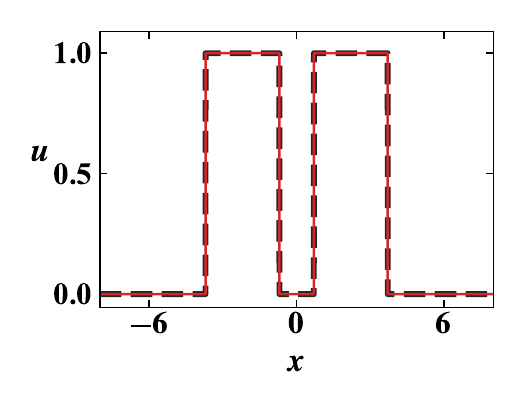}%
      \includegraphics[width=.245\linewidth]{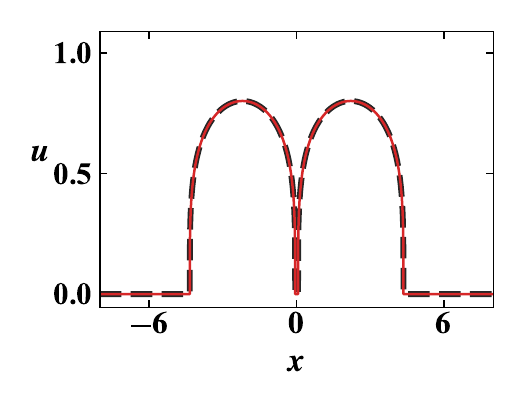}%
      \includegraphics[width=.245\linewidth]{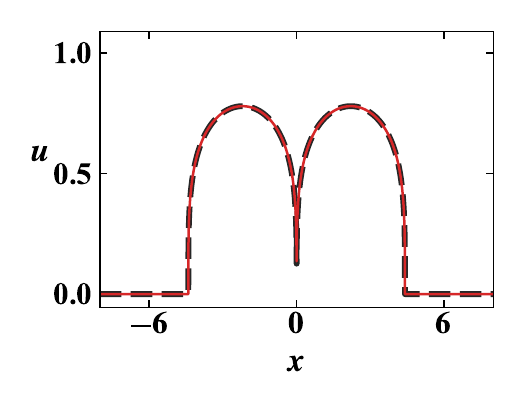}%
      \includegraphics[width=.245\linewidth]{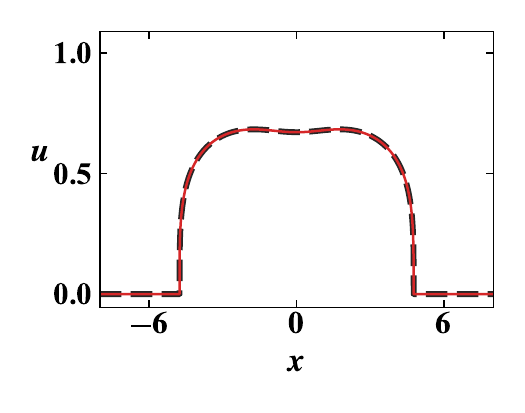}}%
    \vfil
    \hbox{\small%
      \makebox[.245\linewidth][c]{$t=0$}%
      \makebox[.245\linewidth][c]{$t=0.1$}%
      \makebox[.245\linewidth][c]{$t=T_N^*$}%
      \makebox[.245\linewidth][c]{$t=1.5$}}%
    \hbox{%
      \includegraphics[width=.245\linewidth]{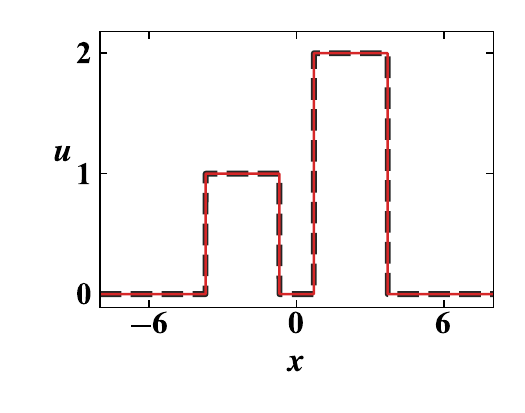}%
      \includegraphics[width=.245\linewidth]{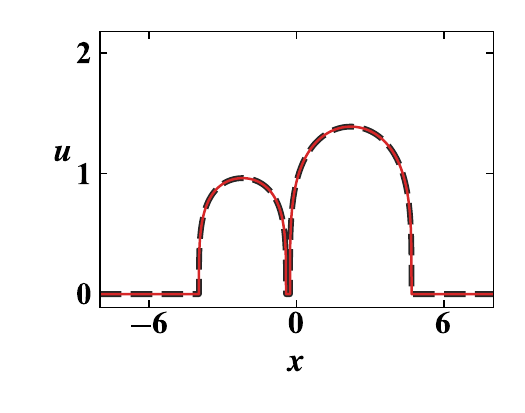}%
      \includegraphics[width=.245\linewidth]{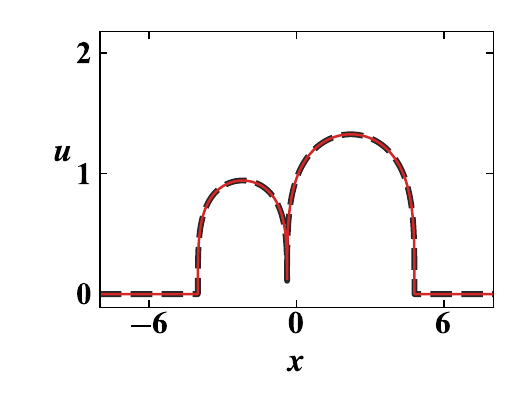}%
      \includegraphics[width=.245\linewidth]{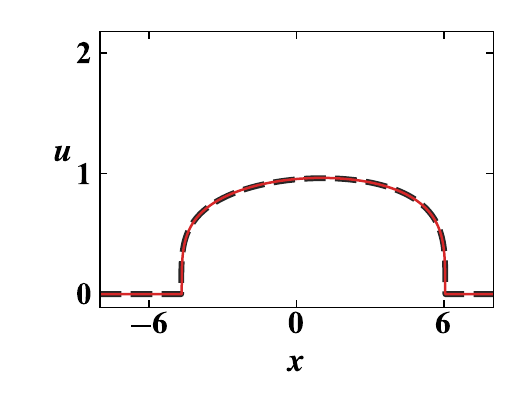}}%
    \vfil}}
\caption{Comparison of numerical and reference solutions for the two-box problem.}
\label{fig:two_box_results}
\end{figure}

The inner fronts first meet at $T_N^*\approx0.73136093$ for equal
heights and at $T_N^*\approx0.13527473$ for unequal heights.
Figure~\ref{fig:two_box_results} compares the computed densities for equal
(top) and unequal (bottom) heights with an 8000-cell finite-volume reference
as the vacuum gap closes and the
density redistributes over the merged support.

For the densities in Figure~\ref{fig:two_box_results} and the mass
errors in Table~\ref{tab:two_box_mass}, we reevaluate $\lambda_N(t)$
using 1024 Gaussian nodes per reference interval. We keep the
coefficients $\boldsymbol{\beta}^p$ of the pressure approximation
and $\boldsymbol{\beta}^{\Gamma}$ of the endpoint trajectories fixed.
The independent quadrature $Q'$ evaluates the mass of the same
reconstructed density.

\begin{table}[htb!]
\centering
\caption{Relative mass errors over the full time interval for the two-box problem.}
\label{tab:two_box_mass}
\vspace{3pt}
\small
\setlength{\tabcolsep}{8pt}
\begin{tabular}{@{}l c cc@{}}
\toprule
Initial data & $T$ & $E_{2,\mathrm{rel}}^{M,Q}([0,T])$
                   & $E_{2,\mathrm{rel}}^{M,Q'}([0,T])$ \\
\midrule
Equal heights   & $2$   & $1.24\times10^{-16}$ & $2.04\times10^{-14}$ \\
Unequal heights & $1.5$ & $1.27\times10^{-16}$ & $1.30\times10^{-13}$ \\
\bottomrule
\end{tabular}
\end{table}

\subsection{Variable-exponent PME with finite-time hole filling}
\label{sec:variable_exponent_hole_filling}

We consider the variable-exponent PME of Ngo and Huang~\cite{ngo2017study}
on $\mathcal D=(-2,2)^2$ over $0\leq t\leq0.7$. With
$r=|\boldsymbol{x}|$ and $\gamma(\boldsymbol{x})=1.1+r^2/4$, the
density satisfies
\begin{equation}
\partial_t u=\nabla\cdot\left(u^{\gamma(\boldsymbol{x})}\nabla u\right),
\qquad
u(\boldsymbol{x},0)=-\sin(2\pi r)\,\mathbf{1}_{(1/2,1)}(r).
\end{equation}
The initial positivity set is the annulus $1/2<r<1$. In the positivity
set, the pressure $p=u^\gamma/\gamma$ satisfies
\begin{equation}
\label{eq:variable_exponent_pressure_pde}
\partial_t p
=\gamma p\,\nabla\cdot\bigl(\nabla p-H\nabla\gamma\bigr)
+\bigl|\nabla p-H\nabla\gamma\bigr|^2,
\end{equation}
where $H(\boldsymbol{x},p)=(p/\gamma)[\log(\gamma p)-1]$.

\begin{figure}[H]
\begin{center}
\mbox{%
\makebox[0.245\textwidth][c]{$t=0$}%
\makebox[0.245\textwidth][c]{$t=0.1$}%
\makebox[0.245\textwidth][c]{$t=T_N^*$}%
\makebox[0.245\textwidth][c]{$t=0.7$}%
}
\\[0pt]
\mbox{%
\includegraphics[width=0.245\textwidth,trim=0 0 0 20bp,clip]{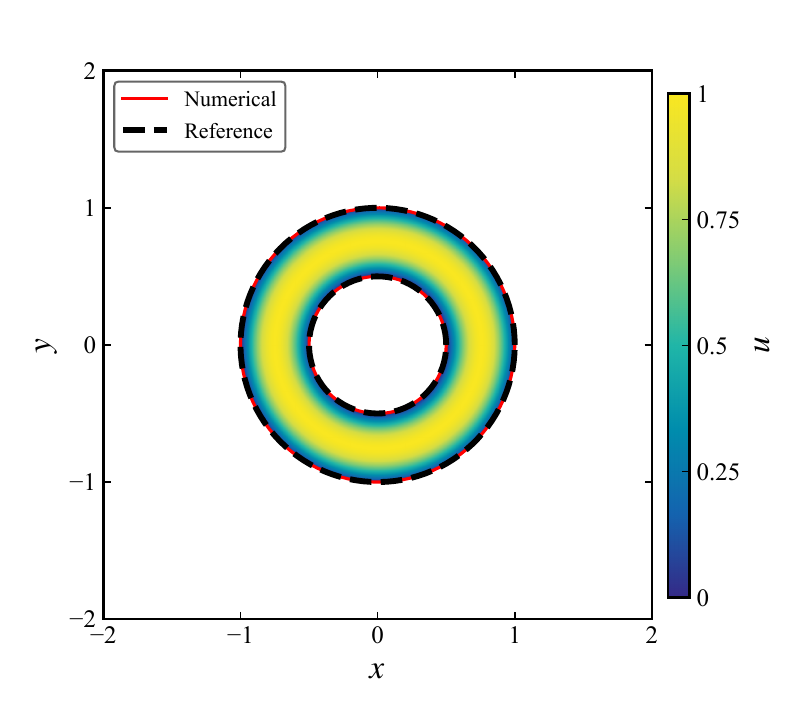}%
\includegraphics[width=0.245\textwidth,trim=0 0 0 20bp,clip]{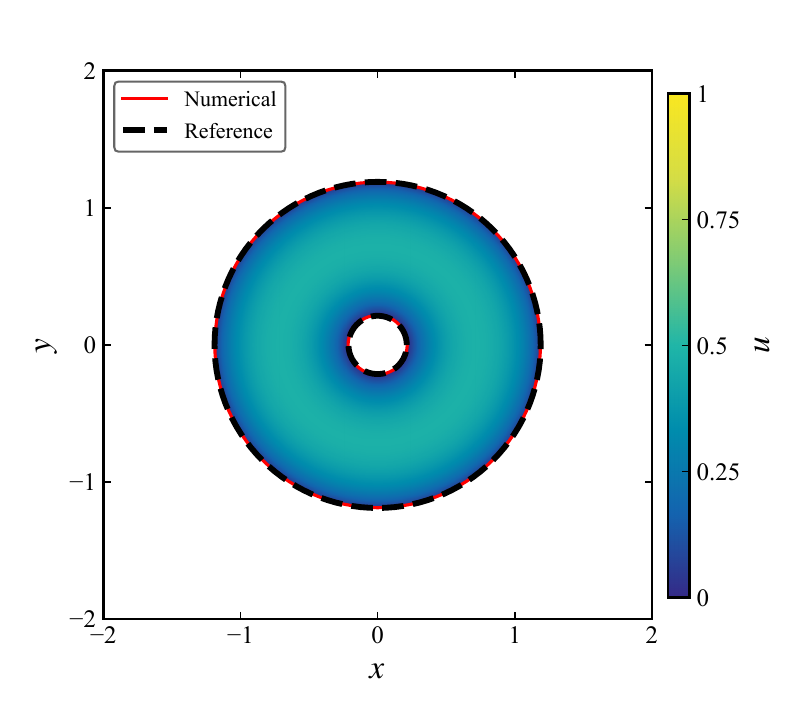}%
\includegraphics[width=0.245\textwidth,trim=0 0 0 20bp,clip]{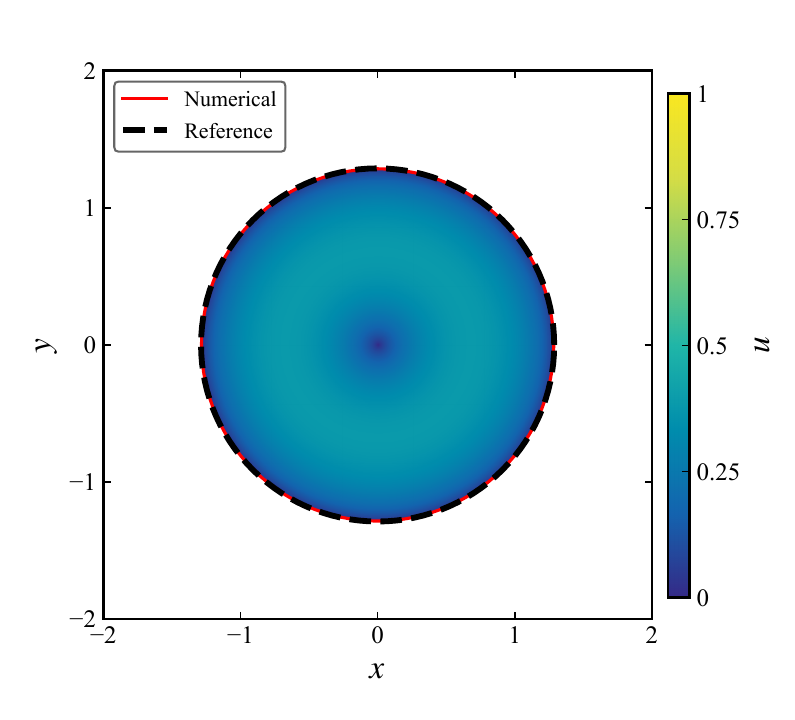}%
\includegraphics[width=0.245\textwidth,trim=0 0 0 20bp,clip]{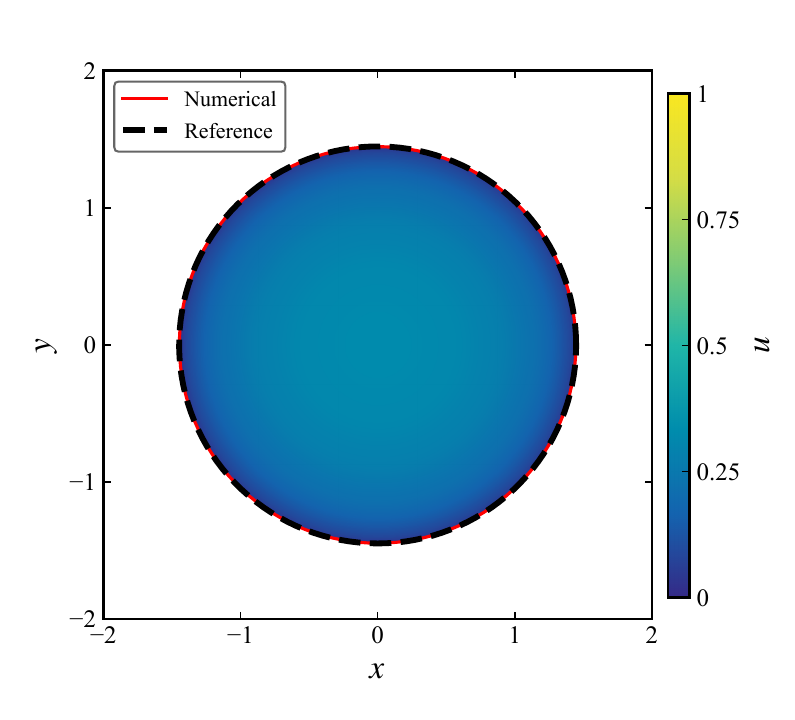}%
}
\end{center}
\vskip-10pt
\caption{Density and free boundaries during hole filling.}
\label{fig:variable_exponent_hole_filling_boundaries}
\end{figure}

The inner free boundary disappears at the computed closure time
$T_N^*\approx0.23200437$. After closure, we solve only for the
coefficients of the pressure approximation and those of the outer
free-boundary radius.
Figure~\ref{fig:variable_exponent_hole_filling_boundaries} shows
the numerical density at $t=0,\,0.1,\,T_N^*,\,0.7$.
The solid red curves show the numerical free boundaries, and the
dashed black curves show the reference free boundaries obtained
from an independent radial computation.

\subsection{Two-dimensional capillary-driven diffusion}
\label{sec:capillary_diffusion}

We now turn to a two-dimensional capillary-driven diffusion problem
based on the constitutive relations in Nooruddin and Blunt
\cite{NooruddinBlunt2016}. The wetting front is the moving boundary
of the region where the effective water saturation is positive.
We treat this front as an augmented free boundary and determine
its coefficients jointly with the pressure coefficients.
This example tests the mass-preserving representation for a general
diffusion coefficient $a(u)$ for which the inverse pressure map
$u=U(p)$ has no closed-form expression. The mass constraint
\eqref{eq:implicit_mass_normalization} determines the normalization
factor implicitly.
The governing equation is
\begin{equation*}
    u_t=\nabla\cdot(a(u)\nabla u),
    \qquad
    a(u)=\frac{u^2(1-u)^5}
    {\frac{5}{19}u^2+(1-u)^3},
\end{equation*}
where $u$ denotes the effective water saturation and the
viscosity ratio is set to $M=1$.
The initial pressure is prescribed as
\begin{equation*}
    p(x,y,0)=P(0.6)
    \left[1-0.4(x^4+y^4)-5.6x^2y^2\right]_+,
\end{equation*}
where $P$ is the pressure transformation defined in
Section~\ref{sec:formulation}.
We compute the solution over $t\in[0,3]$.
The reference solution is computed on a $512\times512$ grid.

\begin{figure}[htb!]
\centering
{\small\makebox[.33\linewidth]{Free boundary}\hspace{1em}%
\makebox[.33\linewidth]{Saturation profile}}\\[2pt]
\includegraphics[width=.33\linewidth]{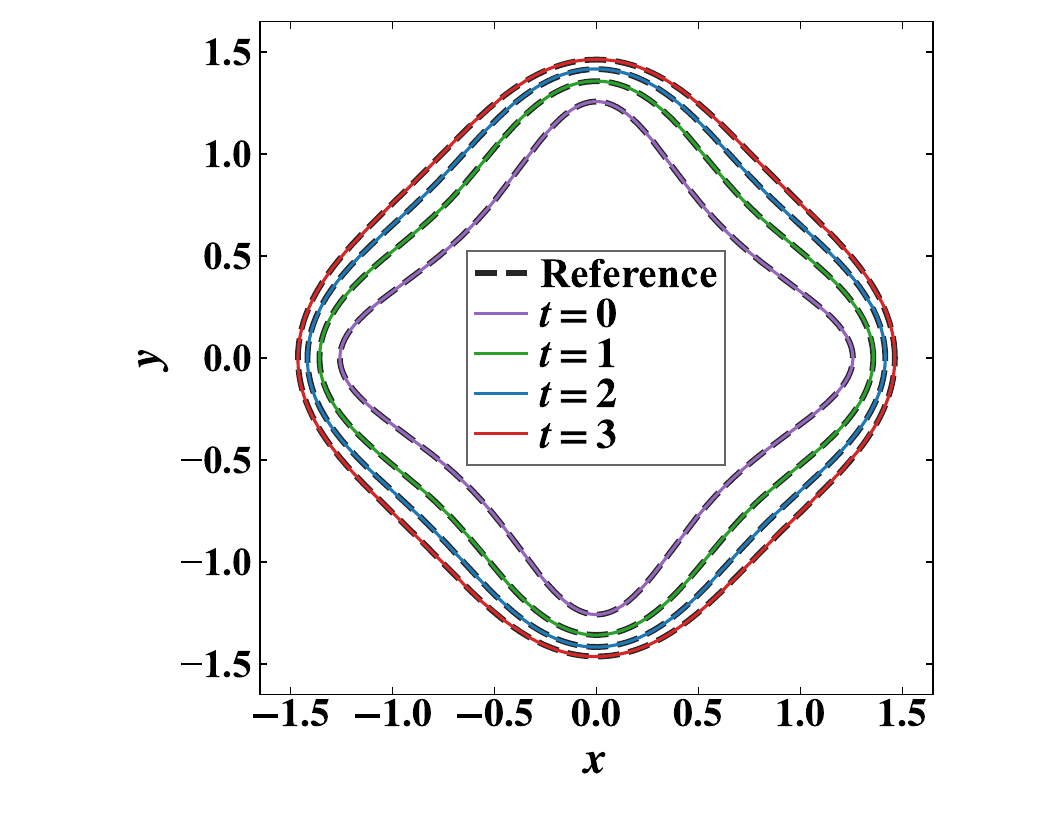}\hspace{1em}%
\includegraphics[width=.33\linewidth]{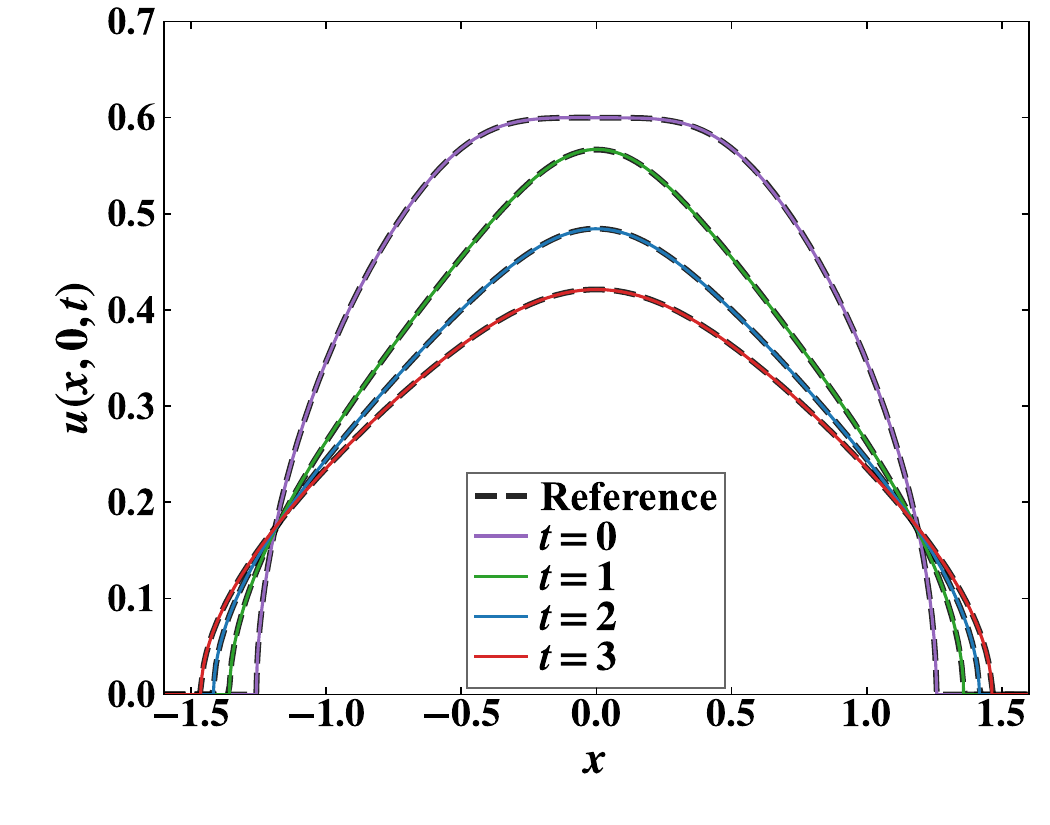}
\caption{Free-boundary and saturation comparisons for capillary-driven diffusion.}
\label{fig:capillary_2d}
\end{figure}

Figure~\ref{fig:capillary_2d} compares the numerical and reference
solutions at $t=0,1,2,3$, showing the wetting front (left) and the
saturation along $y=0$ (right). As the wet region expands, the
computed front closely follows the reference front, and the computed
saturation captures the decrease in peak saturation.

\subsection{Three-dimensional anisotropic nonlinear diffusion}
\label{subsec:anisotropic_pme_3d}

We consider the anisotropic porous medium equation in the slow diffusion
range \(m_i>1\)~\cite{feo2026asymptotic}. For the directional exponents
\((m_1,m_2,m_3)=(2,5/2,3)\), the density \(u\) satisfies
\begin{equation}
  \partial_t u=\partial_{xx}(u^2)+\partial_{yy}(u^{5/2})+\partial_{zz}(u^3),
  \qquad \boldsymbol{x}\in\mathbb R^3,\quad 0<t\leq 1.
  \label{eq:anisotropic_pme_3d}
\end{equation}
We parameterize one pressure \(p_i=P_i(u)\) for each coordinate direction, with
\[
  P_i(u)=\int_0^u m_i s^{m_i-2}\,\mathrm{d}s
        =\frac{m_i}{m_i-1}u^{m_i-1},
  \qquad (p_1,p_2,p_3)=\bigl(2u,\tfrac53 u^{3/2},\tfrac32 u^2\bigr).
\]
In the positivity set \(\Omega(t)\), each directional flux satisfies
\(\partial_{x_i}(u^{m_i})=u\,\partial_{x_i}p_i\). With \(u=p_1/2\), the
pressure equations and the conditions on \(\Gamma(t)=\partial\Omega(t)\)
take the form
\begin{equation}
  \begin{cases}
    \partial_t p_1 = \partial_x(p_1\,\partial_x p_1)
                   + \partial_y(p_1\,\partial_y p_2)
                   + \partial_z(p_1\,\partial_z p_3),
      & \text{in }\Omega(t),\\[2pt]
    p_2=\tfrac53(p_1/2)^{3/2},\qquad p_3=\tfrac32(p_1/2)^2,
      & \text{in }\Omega(t),\\[2pt]
    p_1=p_2=p_3=0, & \text{on }\Gamma(t),\\[2pt]
    V_n=-(\partial_x p_1,\partial_y p_2,\partial_z p_3)\cdot\boldsymbol n,
      & \text{on }\Gamma(t).
  \end{cases}
  \label{eq:anisotropic_mixed_pressure}
\end{equation}
The second line ensures that the three pressures correspond to the same density.
Darcy's law in the last line uses the interior normal trace.

\begin{figure}[htbp]
\centering
\makebox[.245\linewidth][c]{Free boundary}\hfill
\makebox[.245\linewidth][c]{\(t=0\)}\hfill
\makebox[.245\linewidth][c]{\(t=0.5\)}\hfill
\makebox[.245\linewidth][c]{\(t=1\)}\\[.3em]
\makebox[.245\linewidth][c]{\includegraphics[height=.19\linewidth]{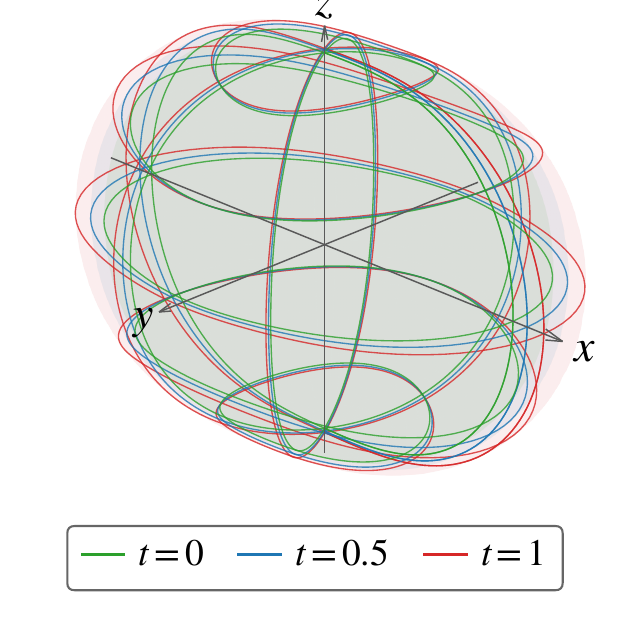}}\hfill
\includegraphics[width=.245\linewidth]{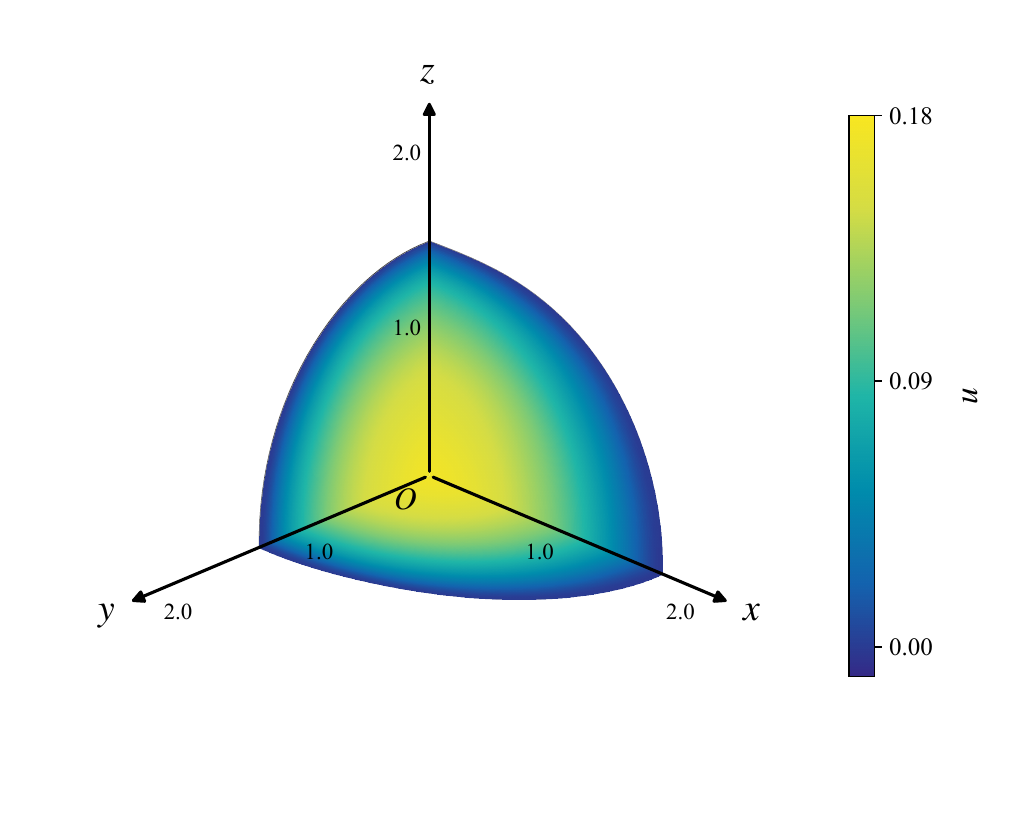}\hfill
\includegraphics[width=.245\linewidth]{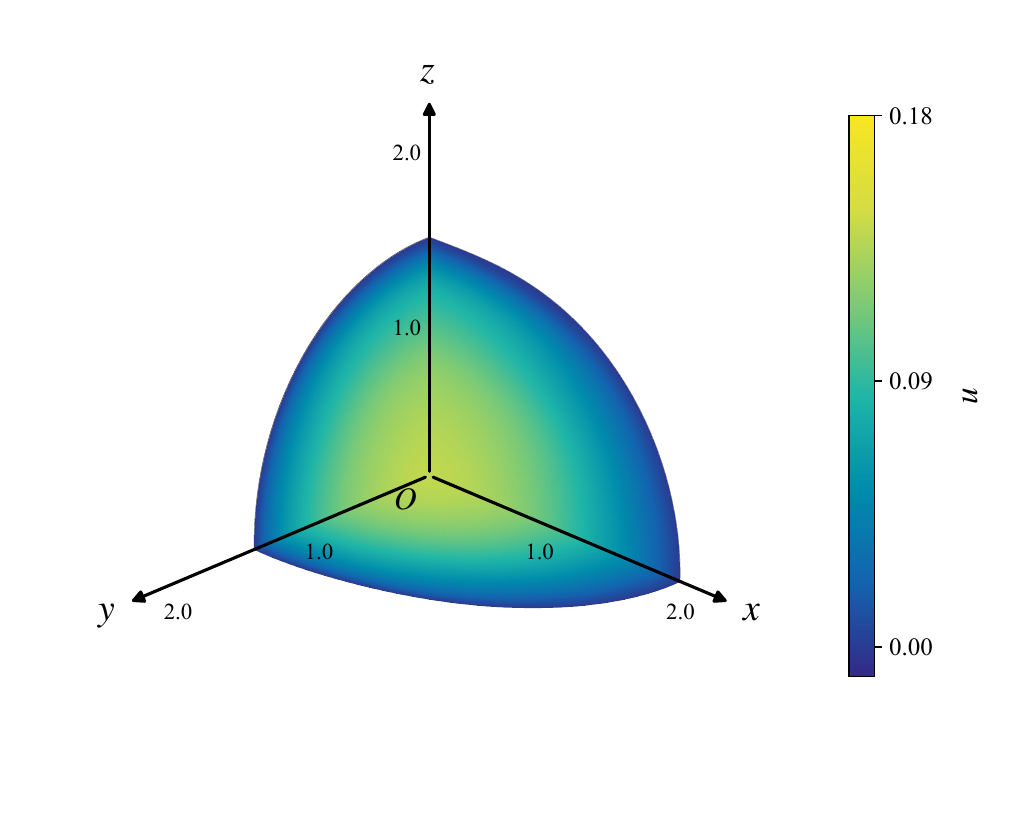}\hfill
\includegraphics[width=.245\linewidth]{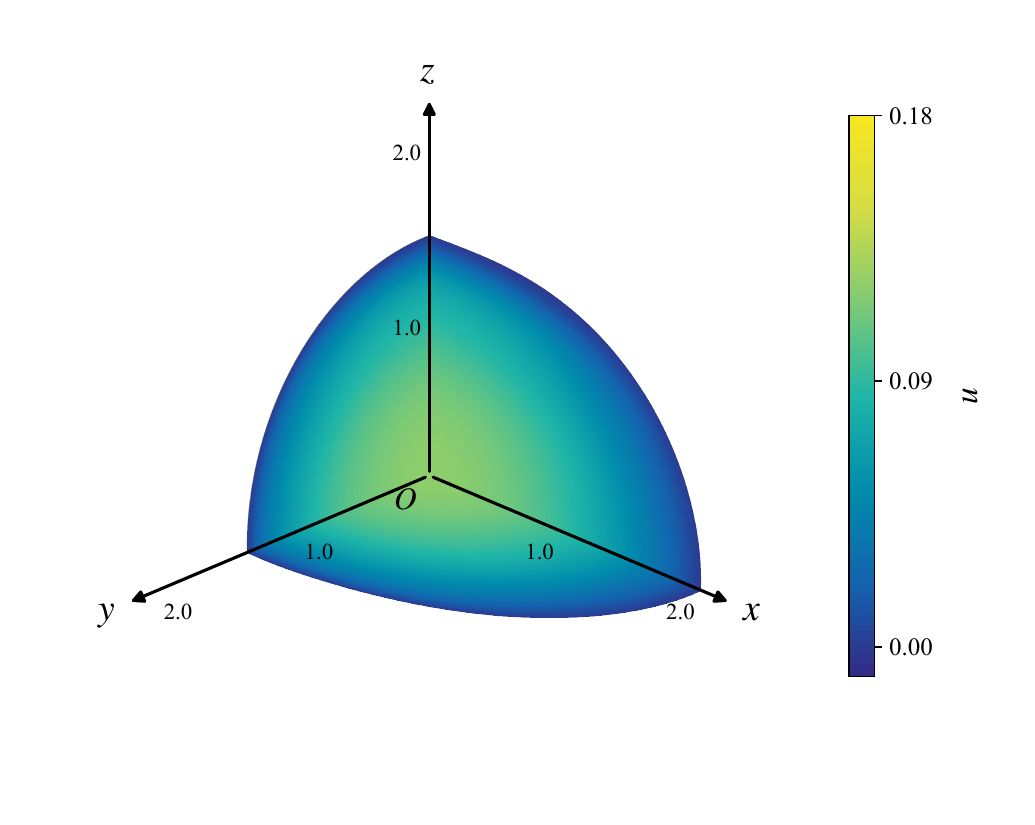}
\caption{Free-boundary and density evolution for three-dimensional anisotropic diffusion.}
\label{fig:anisotropic_pme_3d_evolution}
\end{figure}

We use a numerical approximation of the self-similar fundamental
solution at unit time, with mass $32\pi/105$, as the initial density.
By the self-similar scaling law~\cite{feo2026asymptotic}, the support
radius along axis $i$ is $(1+t)^{a_i}$ times its initial value, with
$(a_1,a_2,a_3)=(7,4,1)/26$.
Figure~\ref{fig:anisotropic_pme_3d_evolution}
shows the free boundary and density computed from \eqref{eq:anisotropic_mixed_pressure}.
Over \(0\leq t\leq1\), the mean outward speed of the computed front is highest
along \(x\), intermediate along \(y\), and lowest along \(z\).

\section{Conclusion}
\label{sec:conclusion}

In this work, we have developed a pressure-free-boundary RFM framework for
the PME and related nonlinear degenerate diffusion problems with moving supports. Introducing
the boundary of moving support as an augmented free boundary allows the
pressure variable and support boundary to be
computed jointly. The pressure is approximated within the evolving
support. This construction
avoids requiring smooth neural basis functions to resolve the loss of
smoothness across the support boundary. The pressure transformation
further avoids directly approximating the density-gradient singularity
that arises for the PME with $m>2$ near a smooth, nondegenerate free
boundary. The finite one-sided pressure gradient determines the normal
boundary velocity through Darcy's law, incorporating the coupling between
the field variable and the space-time geometry into the governing system.
The density is then reconstructed through the inverse pressure
transformation.

Building on this pressure-free-boundary framework, we have constructed a
mass-normalization layer that embeds the prescribed total mass into the
network representation. The continuous construction satisfies the mass
identity, and its quadrature implementation enforces the corresponding
discrete identity. Because mass conservation is imposed as a hard
constraint in the network architecture, these identities hold for every
admissible choice of pressure and free-boundary coefficients, independently
of the approximation errors in the field variable and the space-time
geometry. This construction removes the need for a mass penalty in the
least-squares optimization.
The event-driven extension introduces the event time $T^*$ as an additional
scalar augmented unknown, determined jointly with the pressure and
free-boundary coefficients through a residual system incorporating a
prescribed event condition. Boundary reconstruction and transfer of
terminal numerical data then allow the computation to continue across a
topology change.

Barenblatt benchmarks in one to three dimensions demonstrate accurate
approximations of the pressure, reconstructed density, and free boundary,
with discrete mass errors near machine precision. Independent quadrature
checks also give small mass errors in one and two dimensions.
Support merging and hole filling illustrate the event-driven formulation.
The capillary-driven diffusion example demonstrates mass normalization
with an implicit pressure-density relation, while the anisotropic example
illustrates the extension of the coupled framework to directional
diffusion. These applications extend the method beyond the standard PME.

Future work will extend the pressure-free-boundary framework to degenerate
problems with source and advection terms. Such extensions require adapting
the normalization to the relevant mass balance and formulating consistent
free-boundary motion laws. We have tested the event-driven formulation on
one-dimensional support merging and radially symmetric hole filling and
plan to extend it to topology changes in more complex geometries.
A further direction is to combine the
mass-preserving representation with constraints on energy dissipation,
aiming to reproduce both mass conservation and the dissipative structure
of the governing equation.

\appendix
\section*{Appendix}
\addcontentsline{toc}{section}{Appendix}
\subsection*{Event-driven computation of first contact}
\label{app:barenblatt_contact}
\begin{figure}[htb!]
\centering
\makebox[.31\linewidth]{$m=3$}\hfill
\makebox[.31\linewidth]{$m=5$}\hfill
\makebox[.31\linewidth]{$m=9$}\\[2pt]
\includegraphics[width=.31\linewidth]{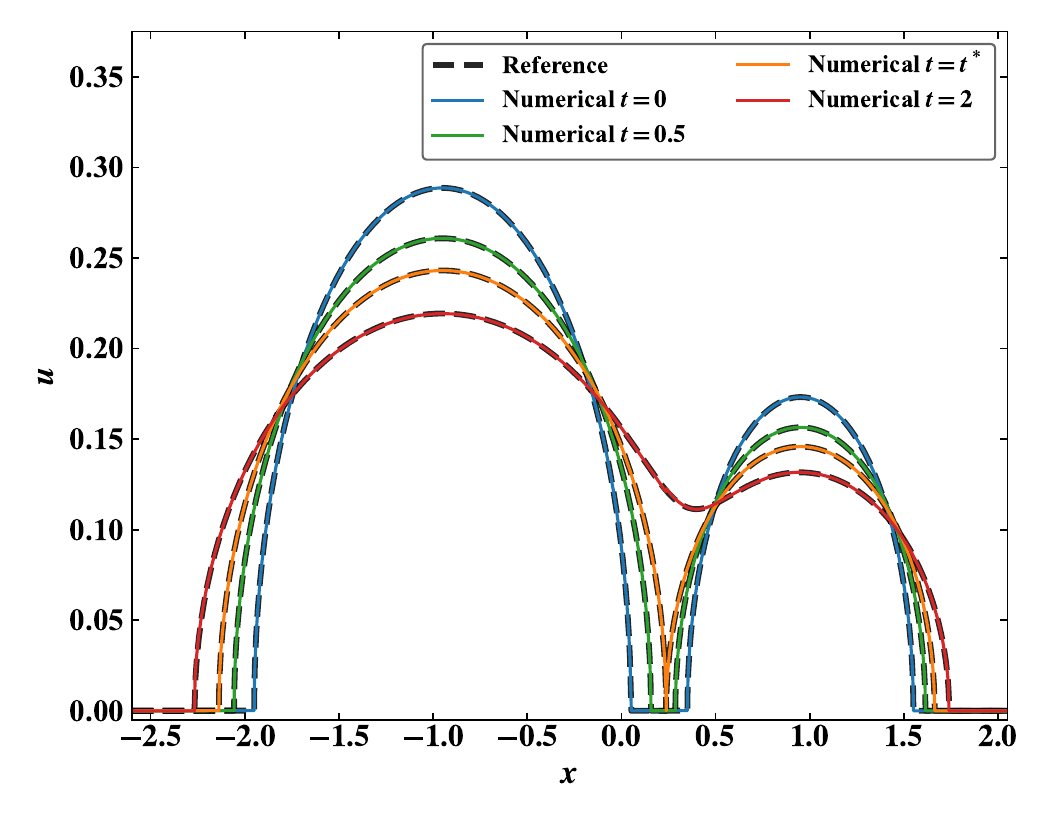}\hfill
\includegraphics[width=.31\linewidth]{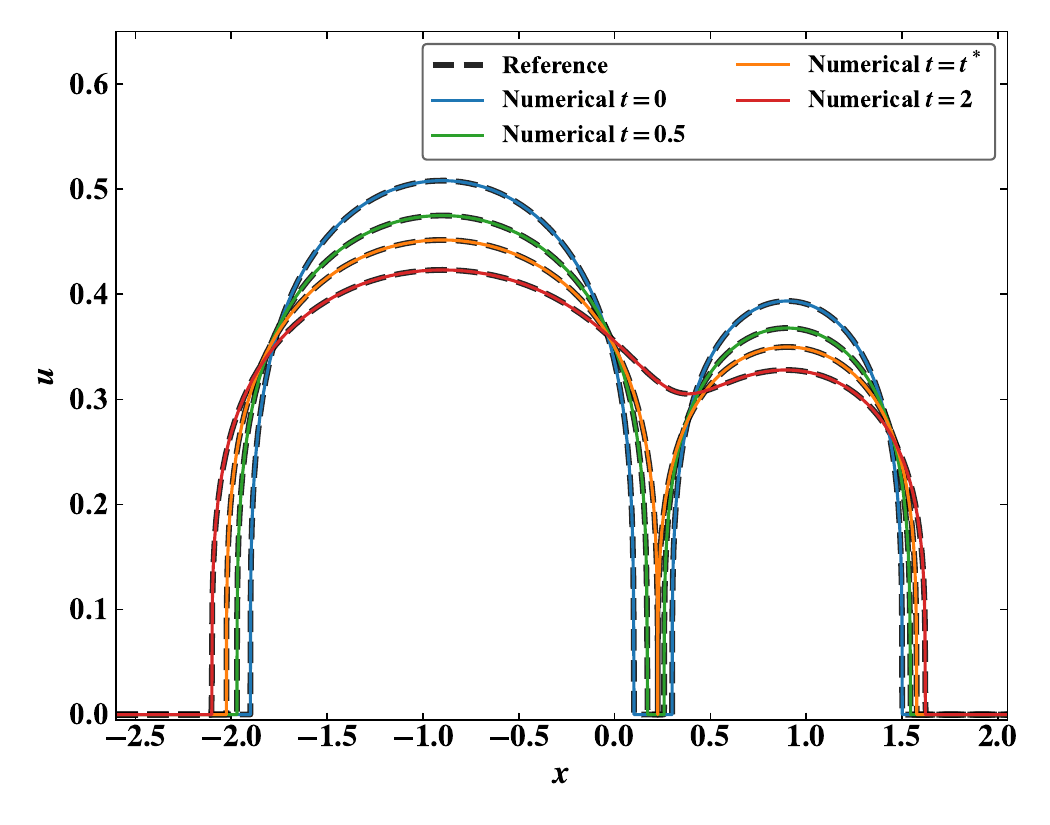}\hfill
\includegraphics[width=.31\linewidth]{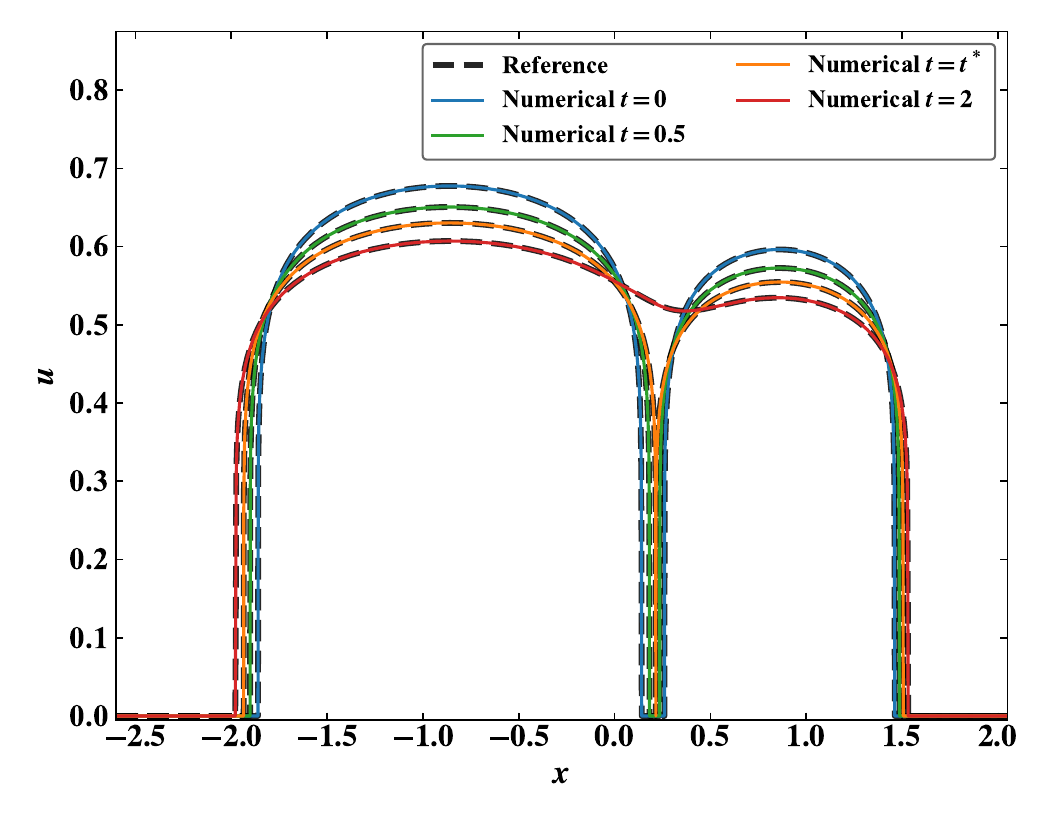}
\caption{Numerical densities (solid) at $t=0$, $t=0.5$, first contact,
and $t=2$. Dashed curves show the exact solutions through first
contact and the finite-volume reference at $t=2$.}
\label{fig:app_contact_density}
\end{figure}

The two Barenblatt solutions have centers $-a$ and $a$ and initial
support radii $r_1=1$ and $r_2=0.6$, respectively.
For $m=3,5,9$ we take $a=0.95,0.90,0.86$, respectively.
Before contact, the radii grow as $r_j(1+t)^{1/(m+1)}$.
The inner free boundaries meet when the sum of the radii equals $2a$,
at time $T_{\mathrm{ref}}^*=(2a/(r_1+r_2))^{m+1}-1$ and position
$x_{\mathrm{ref}}^*=a(r_1-r_2)/(r_1+r_2)$.
We solve for the event time $T_N^*$ jointly with the pressure and free
boundary by requiring the inner boundaries to meet. Their midpoint at
$T_N^*$ gives $x_N^*$. Figure~\ref{fig:app_contact_density} shows the
merger, and Table~\ref{tab:app_contact_errors} reports the errors.

\begin{table}[htb!]
\centering
\caption{Errors in the event time and contact location at support merging.}
\label{tab:app_contact_errors}
\small
\begin{tabular}{lccc}
\toprule
Error measure & $m=3$ & $m=5$ & $m=9$ \\
\midrule
$E_{\mathrm{rel}}^{T^*}$
  & $1.451\times10^{-10}$ & $1.506\times10^{-10}$ & $7.247\times10^{-11}$ \\
$|x_N^*-x_{\mathrm{ref}}^*|$
  & $2.076\times10^{-11}$ & $5.321\times10^{-12}$ & $1.120\times10^{-11}$ \\
\bottomrule
\end{tabular}
\end{table}

\subsection*{Representation of the vacuum region}
\label{app:exterior_vacuum}
For the two-dimensional Barenblatt solution with $m=9$, $C=8/9$ and
$\mathcal D=[-8,8]^2$, we use separate RFM representations for the
interior pressure $p_1$, exterior density $u_2$, and free boundary
$\Gamma_N(t)$. On $\Gamma_N(t)$ we impose $p_1=u_2=0$ and the two-sided
Darcy condition $V_n=-\partial_n p_1+\partial_n p_2$, where
$p_2=m u_2^{m-1}/(m-1)$ and the derivatives are taken from the
respective sides along the outward normal $n$. The exterior density satisfies
$\partial_t u_2=\Delta(u_2^m)$ with zero initial data and $u_2=0$
on the outer boundary $\partial\mathcal D$.

\begin{figure}[htb!]
\centering
\begin{minipage}[c]{.30\linewidth}
\includegraphics[width=\linewidth]{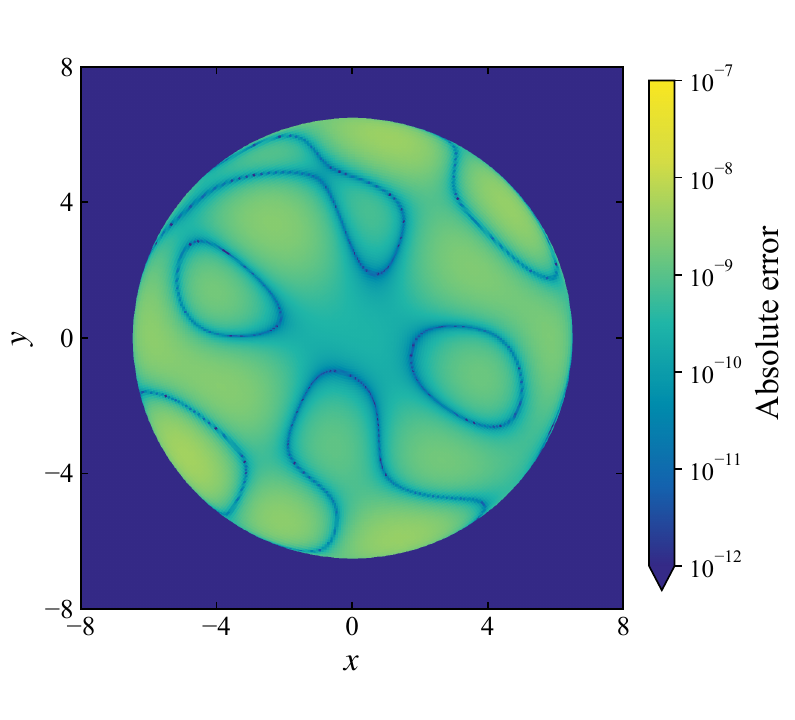}
\end{minipage}\hfill
\begin{minipage}[c]{.30\linewidth}
\includegraphics[width=\linewidth]{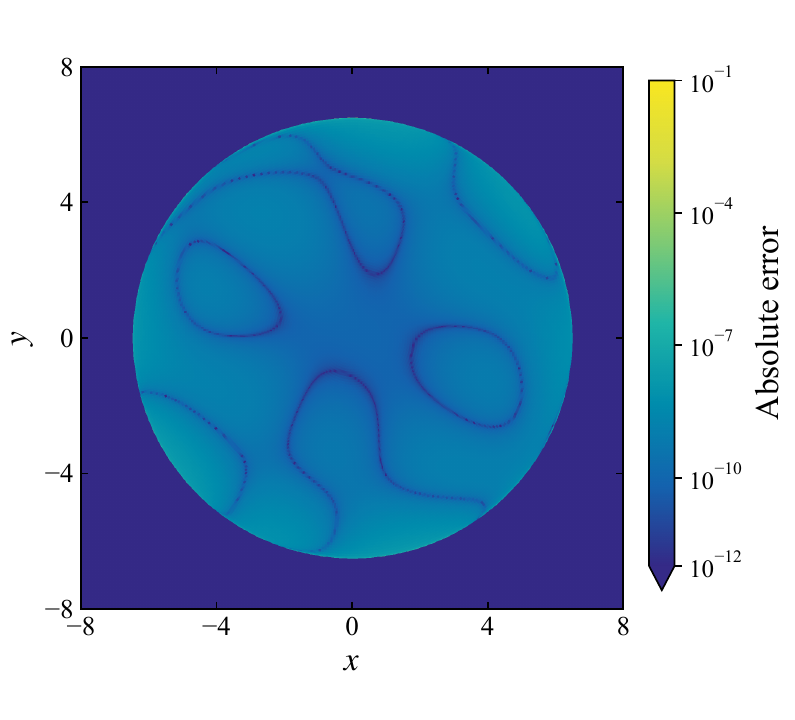}
\end{minipage}\hfill
\begin{minipage}[c]{.36\linewidth}
\includegraphics[width=\linewidth]{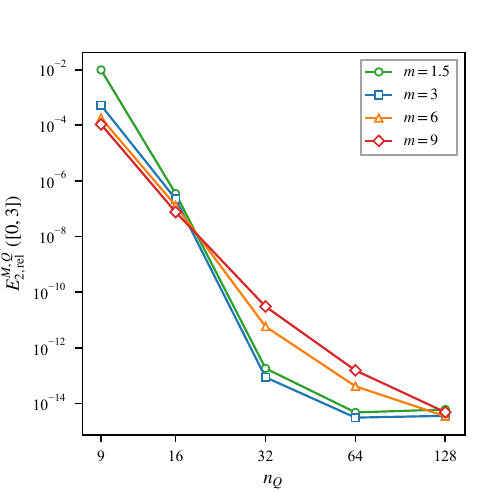}
\end{minipage}
\caption{Absolute errors in the two-phase pressure (left) and density
(middle) for the two-dimensional Barenblatt solution at $T=3$. The
right panel shows the relative mass error $E_{2,\mathrm{rel}}^{M,Q'}([0,3])$
versus $n_Q$ for the one-dimensional Barenblatt solutions.}
\label{fig:app_two_phase_errors}
\end{figure}

At $T=3$ the maximum sampled $|u_2|$ is $1.48\times10^{-17}$.
The two formulations give similar interior errors (Table~\ref{tab:app_two_phase_errors}).
The left and middle panels of Figure~\ref{fig:app_two_phase_errors}
show the pointwise pressure and density errors, respectively.

\begin{table}[htb!]
\centering
\caption{Relative $L^2$ errors at $T=3$, evaluated on the numerical
interior domain of each formulation.}
\label{tab:app_two_phase_errors}
\small
\begin{tabular}{lcc}
\toprule
Formulation & $E_{2,\mathrm{rel}}^p(T)$ & $E_{2,\mathrm{rel}}^u(T)$ \\
\midrule
Single-phase & $7.9986\times10^{-9}$ & $2.4593\times10^{-6}$ \\
Two-phase    & $7.9963\times10^{-9}$ & $2.4599\times10^{-6}$ \\
\bottomrule
\end{tabular}
\end{table}

\begin{samepage}
\subsection*{Quadrature refinement}
For the one-dimensional mass-preserving Barenblatt solutions with
$m=1.5,3,6,9$, we vary the number of normalization quadrature nodes
$n_Q$ from 9 to 128. We fix the pressure trial coefficients and the
free boundary at their values obtained with $n_Q=64$ and recompute
the normalization factor $\lambda_N(t)$ for each $n_Q$. We use the
same independent quadrature $Q'$ to evaluate the reconstructed mass
at 17 equally spaced times on $[0,3]$. The right panel of
Figure~\ref{fig:app_two_phase_errors} shows the resulting errors
$E_{2,\mathrm{rel}}^{M,Q'}([0,3])$. At $n_Q=128$, all four errors
are below $7\times10^{-15}$.
\par
\end{samepage}

\section*{Declarations of competing interests} The authors declare no competing interests.
\section*{Data Availability}
The data for the numerical experiments are available at
\url{https://github.com/SiyuanLang/PME_pressure_freeboundary}.
\section*{Acknowledgments}
This work was funded by the National Natural Science Foundation of China (grant No. 12571431).


\bibliographystyle{unsrt}  
\bibliography{references}

\end{document}